\documentclass[letterpaper, 10pt, journal, onecolumn, final]{IEEEtran}

\usepackage{graphicx}

\usepackage{amssymb,amsmath,amsfonts,amsthm}
\usepackage{microtype}
\usepackage{url}
\usepackage[noadjust]{cite}
\usepackage[hidelinks]{hyperref}
\usepackage{xifthen}
\usepackage{xpatch}
\usepackage{cases}
\usepackage[usenames,dvipsnames,table]{xcolor}
\usepackage{tikz}
\usepackage{algorithm}
\usepackage{algpseudocode}
\usepackage{algorithmicx}
\allowdisplaybreaks
\usepackage[normalem]{ulem}
\usepackage{url}
\usepackage{multirow} %
\usepackage{mathtools}
\usepackage{subfig}

\usepackage{pgfplots}

\def\titleRB/{Macroscopic Optimization of Multi-Agent Systems \\ via Bilevel Strategies}

\title{\LARGE \bf
\RB{\titleRB/}
}

\author{Riccardo Brumali$^1$, Guido Carnevale$^1$, Sonia Martínez$^2$, and Giuseppe Notarstefano$^1$, 

\thanks{$^1$ R. Brumali, G. Carnevale, and G. Notarstefano are with Department of Electrical, Electronic and Information Engineering, Alma Mater Studiorum - Universit\`a di Bologna, Bologna, Italy, {\tt\small {name.surname}@unibo.it}}%
\thanks{$^2$ S. Martínez is with Department of Mechanical and Aerospace Engineering, University of California San Diego, La Jolla, CA, USA, {\tt\small soniamd@ucsd.edu}}%
}%

\newcommand{\RB}[1]{{\color{black} #1}}%

\newcommand{\R}{\mathbb{R}}

\newcommand{\N}{\mathbb{N}}

\newcommand{\E}{\mathbb{E}}

\newcommand{\cA}{\mathcal{A}}
\newcommand{\cC}{\mathcal{C}}
\newcommand{\cE}{\mathcal{E}}
\newcommand{\cG}{\mathcal{G}}
\newcommand{\cI}{\mathcal{I}}

\newcommand{\cM}{\mathcal{M}}
\newcommand{\cN}{\mathcal{N}}

\newcommand{\cP}{\mathcal{P}}
\newcommand{\cS}{\mathcal{S}}

\newcommand{\de}{\mathrm{d}}

\newcommand{\T}{^\top}
\newcommand{\inv}{^{-1}}

\newcommand{\cov}{\text{cov}}
\newcommand{\1}{\mathbf{1}}

\newcommand{\argmin}{\mathop{\rm argmin}}

\newcommand{\norm}[1]{\left\lVert#1\right\rVert}

\newcommand\oprocendsymbol{\hbox{$\square$}}
\newcommand\oprocend{\relax\ifmmode\else\unskip\hfill\fi\oprocendsymbol}
\def\eqoprocend{\tag*{$\square$}}

\newtheorem{theorem}{Theorem}
\newtheorem{proposition}{Proposition}

\newtheorem{lemma}{Lemma}
\newtheorem{assumption}{Assumption}
\newtheorem{remark}{Remark}

\newcommand{\col}{\text{col}}
\newcommand{\tr}{\text{Tr}}
\newcommand{\vect}{\text{vec}}
\newcommand{\diag}{\text{diag}}

\newcommand{\tny}[1]{\text{\tiny #1}}

\newcommand{\ud}{^}
\newcommand{\du}{_}

\newcommand{\step}{\gamma}
\newcommand{\stepx}{\gamma_x}
\newcommand{\stepy}{\gamma_y}
\newcommand{\stepv}{\gamma_v}

\newcommand{\bstepx}{\bar{\step}_{x}}
\newcommand{\bstepxt}{\bar{\step}_{x,1}}
\newcommand{\bstepy}{\bar{\step}_y}
\newcommand{\bstepv}{\bar{\step}_v}

\newcommand{\conv}{\delta}
\newcommand{\bconv}{\bar{\delta}}
\newcommand{\bconveff}{\bar{\delta}'}

\newcommand{\iter}{k}
\newcommand{\iterp}{k+1}

\newcommand{\Proj}{\cP}

\newcommand{\Eig}{\Omega}

\newcommand{\adjKron}{A}

\newcommand{\dimx}{n}
\newcommand{\dimxi}{d}
\newcommand{\dimth}{m}

\newcommand{\cCi}{\mathcal{S}}
\newcommand{\cs}{s} %

\newcommand{\Stat}{\Gamma}
\newcommand{\Equi}{\Pi_\tny{B}}
\newcommand{\Init}{\Xi_\tny{B}}

\newcommand{\Stateff}{\Stat}
\newcommand{\Equieff}{\Pi_\tny{RB}}
\newcommand{\Initeff}{\Xi_\tny{RB}}

\newcommand{\uu}{\bar{u}}

\newcommand{\Syu}{\cS_y^{\uu}}
\newcommand{\Syuinit}{\cS_y^{\uu_0}}

\newcommand{\J}{J}

\newcommand{\f}{f}

\newcommand{\g}{g}
\newcommand{\gi}{\g\du{i}}

\newcommand{\p}{p}
\newcommand{\pn}{p_{n}}
\newcommand{\pstar}{\p^{\star}}

\newcommand{\ZZ}{Z}

\newcommand{\reg}{\str}

\newcommand{\h}{h_{1}}
\newcommand{\heff}{h_{2}}

\newcommand{\Nc}[1]{\text{N}_{#1}}

\newcommand{\Gfgrad}{G_{\tny{\text{$\!\f$}}}}
\newcommand{\Gthgrad}{G_{\tny{\text{$\!\thh$}}}}
\newcommand{\Gggrad}{G_{\tny{\text{$\!\g$}}}}
\newcommand{\Gbggrad}{\bar{G}_{\tny{\text{$\!\g$}}}}
\newcommand{\Gghess}{G_{\tny{\text{$\nabla\! \g$}}}}

\newcommand{\Gphi}{G_{\tny{\text{$\!\phi$}}}}
\newcommand{\Gv}{G_{\tny{\text{$\!\vv$}}}}
\newcommand{\DGv}{\Delta \Gv}

\newcommand{\LyapF}{U}
\newcommand{\LyapeffF}{\tilde{\LyapF}}
\newcommand{\LyapS}{W}
\newcommand{\LyapTot}{V}

\newcommand{\Hess}{H}
\newcommand{\Hessi}{\Hess\du{i}}

\newcommand{\D}{D}

\newcommand{\dyn}{\iota}
\newcommand{\dynF}{\dyn_\tny{\text{$B,1$}}}

\newcommand{\dynseffF}{\dyn_\tny{\text{$B,\!2$}}}

\newcommand{\Rmat}{R}

\newcommand{\bconst}{b}
\newcommand{\bi}{\bconst_1}
\newcommand{\bb}{\bconst_2}
\newcommand{\bbb}{\bconst_3}
\newcommand{\bbbb}{\bconst_4}

\newcommand{\ci}{c_1}
\newcommand{\cc}{c_2}
\newcommand{\ccc}{c_3}

\newcommand{\e}{e_1}
\newcommand{\ee}{e_2}
\newcommand{\eee}{e_3}
\newcommand{\eeee}{e_4}

\newcommand{\Lip}{L}
\newcommand{\Lipf}{\Lip_{\f}}
\newcommand{\Lipmor}{\Lip_{\tny{$\LyapS$}}}
\newcommand{\Lipg}{\Lip_{\g}}

\newcommand{\str}{\mu}

\newcommand{\Lipell}{\Lip_{\ell}}

\newcommand{\x}{x}
\newcommand{\xp}{x^{+}}
\newcommand{\xt}{\x\ud{\iter}}
\newcommand{\xtp}{\x\ud{\iterp}}
\newcommand{\xii}{\x\du{i}}
\newcommand{\xit}{\xii\ud{\iter}}
\newcommand{\xitp}{\xii\ud{\iterp}}

\newcommand{\bax}{\bar{\x}}

\newcommand{\tx}{\tilde{\x}}
\newcommand{\txi}{\tilde{\x}\du{i}}
\newcommand{\txit}{\txi\ud{\iter}}
\newcommand{\txt}{\tx\ud{\iter}}
\newcommand{\hx}{\hat{\x}}

\newcommand{\thh}{\theta}

\newcommand{\y}{y}

\newcommand{\yt}{\y\ud{\iter}}
\newcommand{\ytp}{\y\ud{\iterp}}
\newcommand{\yi}{\y\du{i}}
\newcommand{\yit}{\yt\du{i}}
\newcommand{\yitp}{\ytp\du{i}}
\newcommand{\yjt}{\yt\du{j}}

\newcommand{\q}{q}
\newcommand{\qt}{\q\ud{\iter}}
\newcommand{\qtp}{\q\ud{\iterp}}
\newcommand{\qi}{\q\du{i}}
\newcommand{\qit}{\qt\du{i}}
\newcommand{\qitp}{\qtp\du{i}}
\newcommand{\qjt}{\qt\du{j}}

\newcommand{\rr}{r}
\newcommand{\rt}{\rr\ud{\iter}}
\newcommand{\rtp}{\rr\ud{\iterp}}
\newcommand{\ri}{\rr\du{i}}
\newcommand{\rit}{\rt\du{i}}
\newcommand{\ritp}{\rtp\du{i}}
\newcommand{\rjt}{\rt\du{j}}

\newcommand{\s}{\omega}

\newcommand{\sm}{\bar{\s}}
\newcommand{\smt}{\bar{\s}\ud{\iter}}
\newcommand{\smtp}{\bar{\s}\ud{\iterp}}
\newcommand{\sort}{\s_{\perp}}
\newcommand{\sortt}{\s_{\perp}\ud{\iter}}
\newcommand{\sorttp}{\s_{\perp}\ud{\iterp}}

\newcommand{\z}{z}

\newcommand{\zm}{\bar{\z}}
\newcommand{\zmt}{\bar{\z}\ud{\iter}}
\newcommand{\zmtp}{\bar{\z}\ud{\iterp}}
\newcommand{\zort}{\z_{\perp}}
\newcommand{\zortt}{\z_{\perp}\ud{\iter}}
\newcommand{\zorttp}{\z_{\perp}\ud{\iterp}}

\newcommand{\vv}{v}
\newcommand{\vt}{\vv\ud{\iter}}
\newcommand{\vtp}{\vv\ud{\iterp}}
\newcommand{\vit}{\vv\du{i}\ud{\iter}}
\newcommand{\vitp}{\vv\du{i}\ud{\iterp}}
\newcommand{\vjt}{\vv\du{j}\ud{\iter}}

\newcommand{\vstar}{\vv^{\star}}

\newcommand{\w}{w}
\newcommand{\wt}{\w\ud{\iter}}
\newcommand{\wtp}{\w\ud{\iterp}}
\newcommand{\wi}{\w\du{i}}
\newcommand{\wit}{\wi\ud{\iter}}
\newcommand{\witp}{\wi\ud{\iterp}}
\newcommand{\wj}{\w\du{j}}
\newcommand{\wjt}{\wj\ud{\iter}}

\newcommand{\nn}{\nu}

\newcommand{\nm}{\bar{\nn}}

\newcommand{\nort}{\nn_{\perp}}
\newcommand{\nortt}{\nn_{\perp}\ud{\iter}}
\newcommand{\norttp}{\nn_{\perp}\ud{\iterp}}

\newcommand{\state}{\xi}
\newcommand{\statex}{\state\du{1}}
\newcommand{\statey}{\state\du{2}}
\newcommand{\stater}{\state\du{3}}
\newcommand{\stateq}{\state\du{4}}
\newcommand{\statet}{\state\ud{\iter}}

\newcommand{\stateeff}{\chi}
\newcommand{\stateefft}{\chi\ud{\iter}}
\newcommand{\seffx}{\stateeff\du{1}}
\newcommand{\seffy}{\stateeff\du{2}}
\newcommand{\seffv}{\stateeff\du{3}}
\newcommand{\seffr}{\stateeff\du{4}}
\newcommand{\seffm}{\stateeff\du{5}}

\newcommand{\stateF}{\zeta}
\newcommand{\stateFt}{\stateF\ud{\iter}}
\newcommand{\stateFtp}{\stateF\ud{\iterp}}
\newcommand{\tstateF}{\tilde{\zeta}}
\newcommand{\tstateFt}{\tilde{\zeta}\ud{\iter}}
\newcommand{\tstateFtp}{\tilde{\zeta}\ud{\iterp}}

\newcommand{\seffF}{\eta}
\newcommand{\seffFt}{\seffF\ud{\iter}}
\newcommand{\seffFtp}{\seffF\ud{\iterp}}
\newcommand{\tseffF}{\tilde{\eta}}
\newcommand{\tseffFt}{\tilde{\eta}\ud{\iter}}
\newcommand{\tseffFtp}{\tilde{\eta}\ud{\iterp}}

\newcommand{\sS}{x}
\newcommand{\sst}{\sS\ud{\iter}}
\newcommand{\sstp}{\sS\ud{\iterp}}

\newcommand{\sF}{\zeta}
\newcommand{\sft}{\sF\ud{\iter}}
\newcommand{\sftp}{\sF\ud{\iterp}}
\newcommand{\tsf}{\tilde{\zeta}}
\newcommand{\tsft}{\tsf\ud{\iter}}
\newcommand{\tsftp}{\tsf\ud{\iterp}}

\newcommand{\fslow}{s}
\newcommand{\dims}{n_s}

\newcommand{\ffast}{f}
\newcommand{\dimf}{n_f}

\newcommand{\cSs}{\cS_\sS}
\newcommand{\cSf}{\cS_\sF}

\newcommand{\heq}{h_{\text{eq}}}
\newcommand{\psii}{\psi}

\newcommand{\LyapB}{U}
\newcommand{\LyapR}{W}

\newcommand{\dd}{\delta}
\newcommand{\bd}{\bar{\dd}}
\newcommand{\bdo}{\bar{\dd}_1}

\newcommand{\comp}{\Omega}
\newcommand{\vl}{v}
\newcommand{\vlt}{\vl\ud{\iter}}

\newcommand{\bvlt}{\bar{\vl}\ud{\iter}}
\newcommand{\bvlinit}{\bar{\vl}\ud{0}}

\newcommand{\compvt}{\comp_{\vlt}}

\newcommand{\compbvt}{\comp_{\bvlt}}
\newcommand{\compbvinit}{\comp_{\bvlinit}}

\newcommand{\orderLebesgueVal}{8}
\newcommand{\pgraphVal}{0.5}

\newcommand{\dcVal}{0.05}

\newcommand{\orderLebesgue}{\kappa}

\newcommand{\Poly}{P}
\newcommand{\Polyi}{P\du{i}}

\newcommand{\Polyim}{P\du{i-1}}
\newcommand{\Polyimm}{P\du{i-2}}
\newcommand{\bPoly}{\mathbf{P}}

\newcommand{\pgraph}{\tau}

\newcommand{\drift}{D_{1}}
\newcommand{\drifteff}{D_{2}}

\newcommand{\pr}{\alpha}
\newcommand{\preff}{\alpha'}

\newcommand{\fgt}{F_{1,\stepy}}
\newcommand{\fgteff}{F_{2,\stepv}}

\def\Algo/{BILevel Distributed hypergradient for MACRoscopic Optimization}
\def\algo/{BILD-MACRO}

\def\AAlgo/{Resource-Efficient Bilevel Distributed hypergradient for MACRoscopic Optimization}
\def\aalgo/{REBILD-MACRO}

\def\algoEJC/{MACROPT}

\def\er/{Erd\H{o}s-R\'enyi}

\begin{document}

\maketitle

\begin{abstract}
   This paper proposes a distributed bilevel optimization framework to control the macroscopic behavior of multi-agent systems by adjusting their microscopic states.
   We consider macroscopic behaviors described by probability density functions suitably parameterized by a set of basis functions.
   The parameters combining the basis functions are then considered as macroscopic variables and must be learned simultaneously.
   The interconnection between the arising learning and optimization tasks is formalized as a bilevel optimization problem.
   In this setting, the lower-level problem formalizes the learning task, while the upper-level problem encodes the desired target macroscopic behavior as a function of the agents' microscopic states.
   We propose a distributed strategy to solve the bilevel problem combining a distributed learning mechanism, with a hypergradient-based update of the microscopic states. %
   To mitigate the communication burden of distributed hypergradients, we also propose a communication-efficient variant of our method.
   We prove convergence to stationary points of the bilevel problem for both approaches by relying on timescale separation arguments which allow us to conveniently decompose the analysis of the two levels into the study of the convergence of the lower-level problem and the study of the upper-level problem.
   Finally, we validate the proposed methods through numerical simulations.
\end{abstract}

\section{INTRODUCTION}

The presence of large populations of interacting agents is a common feature in many real-world systems, such as multi-robot applications~\cite{dorigo2021swarm,testa2025tutorial}, smart grids~\cite{suhaimy2022current}, and sensor networks~\cite{lu2014wireless}.
In these settings, global system dynamics are primarily dictated by complex emergent behaviors resulting from local interactions, rather than the isolated actions of individual components.
Therefore, a key aspect in studying these systems is to find strategies to optimize or impose a desired emergent macroscopic behavior~\cite{d2023controlling}.

This problem is commonly approached by describing emergent behaviors through Partial Differential Equations (PDEs).
A control design is first applied for the PDE, then its solution is realized microscopically for each agent through, e.g., a suitable discretization~\cite{nikitin2021continuation}, or by means of a potential function approach~\cite{foderaro2014distributed} to ensure that agents track the calculated macroscopic solution.
Within this framework, the work~\cite{sinigaglia2025robust} formulates an optimal control problem in terms of an Advection-Diffusion PDE, with the goal of determining an optimal velocity field driving the swarm towards a desired target distribution.
Following the ideas of~\cite{nikitin2021continuation}, the work in~\cite{maffettone2022continuification} addresses the problem of controlling the macroscopic behavior of a multi-agent system over a ring domain.
In addition, the framework has been extended to the leader-follower settings~\cite{maffettone2025leader} and to the shepherding problems~\cite{di2025continuification} (see~\cite{long2020comprehensive} for a survey on this topic). 
In both cases, two populations of agents are considered but only one is suitably controlled to steer the overall system towards a desired macroscopic behavior. 
Closely related to the shepherding problem applications, the authors of~\cite{ko2021model}
combine a random batch method to efficiently approximate the system dynamics and Model Predictive Control (MPC) to stabilize the approximation error over long time horizons.
Similarly, in~\cite{sinigaglia2022density}, an optimal control problem for controlling the density of a swarm of particles is considered, where the actuation is performed at the boundary of the domain.
 Boundary control techniques have been combined with the leader-follower paradigm in~\cite{PF-MK:11} to solve a deployment problem of multiagent system along planar curves.

Other works cast the problem as an Optimal Transport (OT) problem, see~\cite{peyre2019computational} for a comprehensive overview on this topic.
In~\cite{bandyopadhyay2014probabilistic} the authors propose a distributed strategy to solve an OT problem and apply it to a multi-agent formation control problem.
In~\cite{krishnan2018distributed}, a Laplacian-based distributed algorithm that solves a Monge-Kantorovich OT problem is presented to achieve target agent distributions while minimizing transport (distance) costs.
Later, the authors of~\cite{gao2026banach} introduce a safe swarm control strategy that makes use of the so-called Banach control barrier functions, and define control strategies that specifically focus on OT algorithms.

Closely related to the OT problem, the authors of~\cite{emerick2023continuum} study a tracking problem defined over a Wasserstein space where a continuous swarm of agents has to track a second one.
The work~\cite{emerick2026distributed} analyzes the problem of designing distributed controllers for continuous swarms, formalizing them as differential operators.
Other applications of these PDE-based and OT-based approaches include motion planning~\cite{meurer2011finite}, sensor placement~\cite{ghimire2024stein}, and coverage control~\cite{krishnan2022multiscale, todescato2017multi}.

On the other hand,~\cite{brumali2025distributed} considers the problem from a different perspective. 
There, it is proposed a distributed algorithm where agents directly optimize their microscopic state while simultaneously learning their macroscopic behavior 
through a Kernel Density Estimation (KDE) mechanism.
Later,~\cite{brumali2025feedback} extends the framework to a feedback-based optimal control scenario.

In all of the above, the design of scalable strategies that solve the problem for large populations of agents is a recurring challenge and the design of distributed strategies that rely on local computation and neighboring communication only are particularly appealing (see~\cite{giselsson2018large,nedic2018distributed,yang2019survey}).
In this context, a key aspect concerns the estimation of the system macroscopic behavior which is unknown to individual agents.
Hence, the distributed macroscopic control problem can be seen as a combination of two interconnected tasks: (i) the learning of the macroscopic configuration and (ii) the optimization of that behavior through the adjustment of microscopic states.

With the aim of solving both tasks simultaneously, we introduce a distributed bilevel optimization framework.
See~\cite{zhang2024introduction}, for an introduction to bilevel optimization. 
In centralized settings, a solution strategy for bilevel optimization problems~\cite{shi2005extended} consists of replacing the inner-level optimization by the constraints characterizing the optimality of the  solution.
More recently, the authors of~\cite{ghadimi2018approximation} propose a hypergradient-based solution that relies on two nested optimization loops: one for the inner-level problem and one for the outer-level problem.
Further, a theoretical analysis of the convergence properties of these methods is provided.
Later, single-loop hypergradient-based methods are proposed in~\cite{chen2022single,hong2023two}, where the updates of the inner- and upper-level are performed concurrently in the same optimization loop.
These hypergradient-based methods typically require strong-convexity assumptions on the inner-level problem and expensive computations involving the Hessian of the inner-level objective.
To mitigate these issues, value-function approaches \cite{liu2021value, liu2022bome} recast the bilevel structure into an equivalent single-level problem by constraining the lower-level objective to match its optimal value function.
While these first-order methods relax the strong-convexity requirement, they demand nested optimization loops to evaluate the value function.
Thus, relying on a finite number of inner steps introduces residual errors and ensures convergence only to a neighborhood of a stationary point of the bilevel problem.

Both strategies have been extended to distributed settings, where inner and outer problems are solved via consensus algorithms. 
Distributed hypergradient methods are proposed in \cite{yang2022decentralized, chen2023decentralized}, and subsequently generalized by \cite{zhu2024sparkle} into a unified framework that standardizes the description of gradient-based methods and enables a single, common convergence analysis.
Conversely, distributed value-function approaches are investigated in \cite{niu2026hessian}, which introduces a penalty-based algorithm with a small-gain convergence analysis. 
Finally, instead of standard consensus steps, \cite{lu2022stochastic} explicitly imposes agent agreement as an optimization constraint, then solving the problem via an augmented Lagrangian method.

The main contributions of this paper are threefold.
First, we model the macroscopic behavior of a multi-agent system over a space as a parameterized Probability Density Function (PDF).
In detail, we consider behaviors that can be described by exponential family distributions.
These parameters need to be learned and provide a compressed representation of the current macroscopic configuration.
We then propose a bilevel optimization setting that can simultaneously tackle the estimation and optimization tasks. 
More precisely, the upper-level problem optimizes a macroscopic cost function based on the compressed representation, while the lower-level problem estimates the macroscopic configuration from microscopic states.
Unlike most existing approaches to distributed bilevel optimization, the proposed framework does not rely solely on consensus formulations.
At the upper level, each agent optimizes its own microscopic state.
These states are coupled through the macroscopic model, i.e., the solution of the lower-level problem, yet the agents are not required to reach consensus at the optimum.

Second, we propose \Algo/ (\algo/), a fully distributed method to solve the proposed problem.
This algorithm consists of three interconnected blocks: (i) a distributed estimation strategy to locally learn a unique macroscopic representation in each agent, (ii) a hypergradient-based update on the microscopic states to optimize the emergent behavior, and (iii) a consensus mechanism to locally reconstruct global unavailable quantities from neighboring communication.

Third, we introduce \AAlgo/ (\aalgo/), a variant of \algo/ that significantly reduces the communication burden involved in the distributed hypergradient computation.
For both algorithms, a formal analysis is provided showing convergence to stationary points of the bilevel problem via timescale separation arguments.
As a side result, we provide an alternative analysis for a generalized projected gradient method, based on the Moreau envelope of the associated, possibly nonconvex cost function.

Compared to the previous work~\cite{brumali2025distributed} (and its optimal-control extension~\cite{brumali2025feedback}), the proposed bilevel optimization framework allows us to estimate the macroscopic state without requiring a predefined spatial discretization, which is instead needed in~\cite{brumali2025distributed}.
Further, the proposed strategies allow for the definition of a trade-off between the accuracy of the macroscopic representation and the communication burden required for its estimation, avoiding the fixed overhead of~\cite{brumali2025distributed} where the data exchange is strictly tied to the spatial grid resolution.
Indeed, the fewer basis functions are used to represent the macroscopic state, the less communication is required for its estimation.
On the other hand, a larger number of basis functions allows for a more accurate representation of the macroscopic state at the cost of a higher communication burden.

A preliminary conference version of this work was presented in~\cite{brumali2026distributed}. 
However, the short version~\cite{brumali2026distributed} does not include theoretical proofs and is restricted to a Maximum Likelihood Estimation (MLE) formulation of the lower-level problem which can be seen as a special case of the more general framework presented in the present paper.
In this paper, we extend that early work by proposing a generalized algorithm and its communication-efficient variant. 
Furthermore, we provide a comprehensive theoretical analysis of their convergence properties.

The paper is organized as follows. In Section~\ref{sec:problem_setup} we state the problem setup, in Section~\ref{sec:algo} we present the \algo/ algorithm and its convergence properties, while in Section~\ref{sec:aalgo} we introduce \aalgo/. Then, in Section~\ref{sec:convergence} and Section~\ref{sec:convergence_eff} we theoretically analyze our methods. Then, in Section~\ref{sec:simulations} we validate our algorithms through numerical simulations. \\%
\paragraph*{Notation}
The symbol $\col(x_1,\dots,x_N)$ denotes the column stacking of the vectors $x_1,\dots,x_N$. $\diag(M_1,\dots,M_N)$ denotes the block diagonal matrix with matrices $M_1,\dots,M_N$ on the diagonal.
While $I_m$ denotes the identity matrix in $\R^{m\times m}$.
We indicate with $1_N$ and $0_N$ the vectors of $N$ ones and $N$ zeros, respectively, while $0_{n\times m}$ is the $n\times m$ zero matrix.
Dimensions are omitted when they are clear from the context.
Then $\otimes$ is the Kronecker product. 
We denote the set of positive real numbers as $\R_{+}$. 
Given $v\in \R^n$ and $M \in \R^{n \times n}$, $\norm{v}$ is the Euclidean norm of $v$, while $\norm{M}_F$ is the Frobenius norm of $M$.
Given $f: \R^{n} \times \R^{m} \to \R$, $\nabla_1 f(x,y)\in\R^{n}$ and $\nabla_2 f(x,y)\in\R^{m}$ are the gradients of $f$ with respect to its first and second arguments evaluated at $(x,y)$, respectively.
Then $\nabla_{1,2}^2 f(x,y)\in\R^{n \times m}$ and $\nabla_{2}^2 f(x,y)\in\R^{m \times m}$ are the mixed and second-order gradients with respect to the second argument of $f$, respectively.
$\E[\cdot]$ and $\cov[\cdot]$ are the expectation and covariance operators.

\section{Problem Setup and Bilevel Reformulation}\label{sec:problem_setup}
We consider a large-scale multi-agent system composed of $N$ cooperating agents that want to self-organize to achieve a desired macroscopic behavior. 
Agents can access only their local information and can communicate with each other following the edges of a directed graph $\cG \coloneq \left(\cI, \cE, \cA\right)$.
In particular, we consider $\cI\coloneq \{1,\dots,N\}$ as the set of nodes, i.e., the agents, $\cE \subset \cI \times \cI$ as the set of edges, and $\cA \in \R^{N \times N}$ as the weighted adjacency matrix such that the $(i,j)$-entry $a\du{ij} > 0$ if $(j,i)\in\cE$ , otherwise $a\du{ij} = 0$.
By convention, the graph $\cG$ includes a self-loop for each node, i.e., $(i,i) \in \cE$ for every $i\in\cI$.
We define the set of in-neighbors of agent $i$ as $\cN\du{i} \coloneq \{j \in \cI \mid (j,i) \in \cE\}$.

The following assumption formalizes the class of graphs we consider in this work.
\begin{assumption} \label{ass:graph}
   The graph $\cG$ is strongly connected and the weighted adjacency matrix $\cA$ is doubly stochastic. \oprocend
\end{assumption}
For each agent $i$, we identify with $\xii \in \cCi \subset \R^{\dimxi}$ its microscopic state and we denote with $\x \coloneq \col(\x\du{1},\dots,\x\du{N}) \in \R^{\dimx}$, where $ \dimx \coloneq N \dimxi$, the stacked microscopic states of the system.
We formalize this problem as
\begin{align}\label{eq:general_problem}
   &\min_{\x \in \cCi^N} \int_{\cCi} \J(\rho(\cs,\x)) \de \cs, \tag{P1}
\end{align}
where $\J: \R_+ \to \R$ is a performance criterion, and $\rho: \cCi \times \R^{\dimx} \to \R_+$ is a function that describes the macroscopic behavior of the system.
This setup may arise in various applications, such as a swarm of robots that want to organize themselves to achieve a certain density in space. 
The microscopic state $\xii$ of each robot is its position, while the macroscopic behavior of the system is the robot density in space. 
Then, $\rho$ is a function of $\x$, associating to each point $\cs\in \cCi$ the density of robots in that position.

\begin{figure}[t]
   \centering
   \includegraphics[scale=0.86]{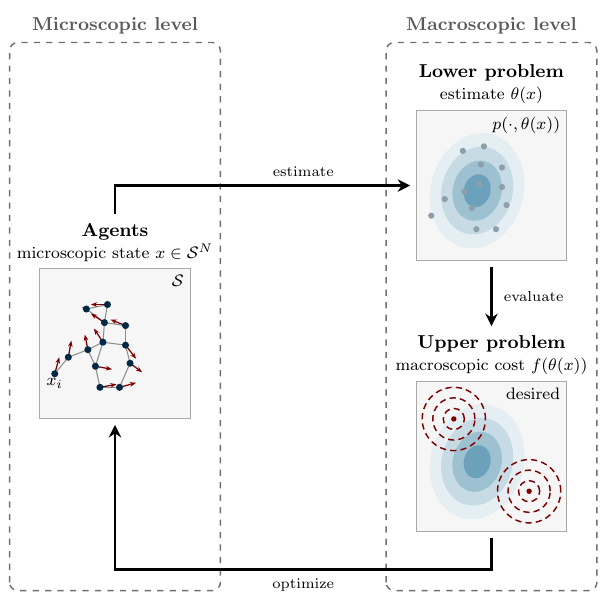}
   \caption{Graphical sketch of our the bilevel reformulation.}
   \label{fig:TAC:problem_sketch}
\end{figure}

\subsection{Bilevel Reformulation}
As the true density $\rho(\cdot, \x)$ is generally unknown, we introduce a parametric family $\p: \cCi \times \R^{\dimth} \to \R_+$ to approximate the macroscopic behavior.
To this end, let $\thh: \R^{\dimx} \to \R^{\dimth}$ be a mapping that extracts a lower-dimensional representation $\thh(\x)$ from the microscopic state $\x$. The macroscopic behavior of the system is then modeled by $\p(\cdot, \thh(\x))$.
For example, $\thh(\x)$ can be the result of a model reduction or feature encoding operator, see also Remark~\ref{rem:setup}.

We reformulate Problem~\eqref{eq:general_problem} by means of a macroscopic cost function $\f : \R^{\dimth} \to \R$ such that 
\begin{align*}
   \f(\thh(\x)) = \int_{\cCi} \J(\p(\cs, \thh(\x))) \de \cs.   
\end{align*}
Namely, we consider the following optimization problem:
\begin{align}\label{eq:initial_problem}
   \min_{\x\in\cCi^N} \f(\thh(\x)). \tag{P2}
\end{align}

To solve Problem~\eqref{eq:initial_problem}, the agents need the knowledge of $\thh(\x)$.
However, as $\thh(x)$ is an emergent large-scale feature of the system, it usually does not have a known expression.
Therefore, it must be estimated from the microscopic state $\x$.
To this end, we constrain $\thh(\x)$ to be the solution of an estimation problem and we reformulate Problem~\eqref{eq:initial_problem} as a bilevel optimization problem. Namely, 
{
\def\theequation{P3}%
\begin{subequations}\label{eq:bilevel_problem}
   \begin{align}
       &\min_{\x\in\cCi^N} \quad\f(\thh(\x)) \tag{P3\textsc{u}}\label{eq:upper_problem} \\
       &\hspace{5pt}\text{s.t.} \quad \ \thh(\x) \in \argmin_{\y \in \R^{\dimth}} \frac{1}{N} \sum_{i=1}^{N} \gi(\xii, \y) \tag{P3\textsc{l}}\label{eq:inner_problem}
   \end{align}
\end{subequations}
}
where $\gi: \R^{\dimxi} \times \R^{\dimth} \to \R$.
A graphical representation of this problem setup is shown in Fig.~\ref{fig:TAC:problem_sketch}.

For notational convenience, we let $\ell: \R^{\dimx} \to \R$ and $\g : \R^{\dimx} \times \R^{\dimth} \to \R$ 
\begin{align*}
   \ell(\x) \coloneq \f(\thh(\x))
   \quad \text{and} \quad
   \g(\x,\y) \coloneq \frac{1}{N}\sum_{i=1}^{N} \gi(\xii,\y).
\end{align*}

\begin{remark}\label{rem:setup}
   Considering the multi-robot scenario described after Problem~\eqref{eq:general_problem}, $\thh(\x)$ could be a function associating the robots spatial configuration to a set of parameters of a chosen density model describing the distribution or density of robots in the environment. \oprocend 
\end{remark}

In the following assumptions, we characterize the properties of the set $\cCi$ and the cost functions $\f$ and $\g$ that we consider in this paper.%

\begin{assumption}\label{ass:upper_cost}
   The set $\cCi \subset \R^{\dimxi}$ is non-empty, convex, and compact, and $\f$ is twice continuously differentiable.
   \oprocend
\end{assumption}
\begin{assumption}\label{ass:lower_cost}
   For all $\x \in \cCi^N$, the function $\g(\x, \y)$ is $\reg$-strongly convex with respect to $\y$ and three times continuously differentiable with respect to both $\y$ and $\x$. \oprocend
\end{assumption}

\subsection{Macroscopic description}

Following the idea of Remark~\ref{rem:setup}, we consider $\thh(\x)$ as a parametrization of the density of the microscopic state $\x$.
In detail, we model the agents' density as an exponential-family distribution $\p : \cCi \times \R^{\dimth} \to \R_+$. 
Namely, given a parameter vector $\y \in \R^{\dimth}$, we define %
\begin{align}\label{eq:exp_family}
    \p(\cs, \y) \coloneq \frac{e^{\y\T \phi(\cs)}}{\ZZ(\y)},
 \end{align}
where $\phi : \cCi \to \R^{\dimth}$ is a function of sufficient statistics (e.g., a polynomial or sinusoidal function) and $\ZZ(\y) \coloneq \int_{\cCi} e^{\left(\y\T \phi(\cs)\right)} \de \cs$ is a normalization factor.
\begin{remark}\label{rem:p_is_a_pdf}
   Note that, for any fixed $\y \in \R^{\dimth}$, the function $\p(\cs, \y)$ is a PDF of $\cs \in \cCi$. 
   Therefore for all $i \in \cI$, we can interpret the microscopic state $\xii \in \cCi$, as a sample drawn from the PDF $\p(\cdot, \thh(\x))$, where $\thh(\x)$ is the parameter vector that describes the agents' microscopic states $\x$. 
   Further, the sufficient statistics $\phi$ can be interpreted as a set of basis functions that describe the agents' density. 
   The larger its dimension, the more complex densities can be described by $\thh(x)$.
   \oprocend
\end{remark}

\begin{remark}\label{ex:g}
   Examples of functions $\gi(\xii, \y)$ that satisfy Assumption~\ref{ass:lower_cost} considering a parametric density $\p(\x, \y)$ as in~\eqref{eq:exp_family} are the ones based on Noise-Contrastive Estimation (NCE) and Maximum Likelihood Estimation (MLE).
   In particular, in the numerical simulations of this Section, we consider the NCE case.
   While, the MLE case boils down to a our previous work~\cite{brumali2026distributed}. \oprocend   
\end{remark}

\section{\algo/: Design and Convergence Properties} \label{sec:algo}
\begin{figure}[t]
   \centering
   \includegraphics[scale=0.84]{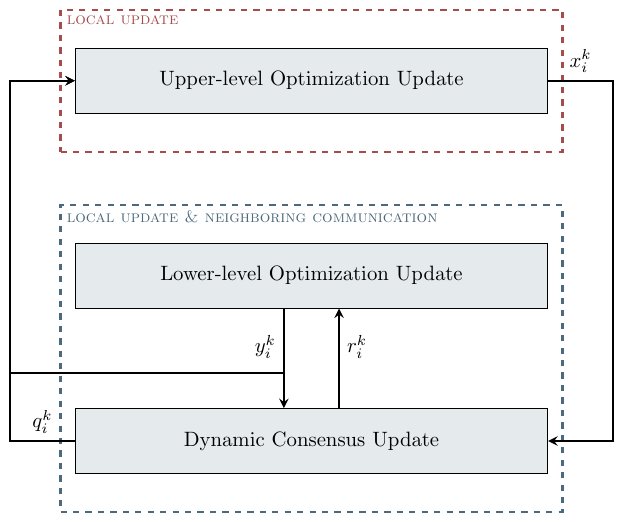}
   \caption{Block diagram representation of \algo/}
   \label{fig:algo_block}
\end{figure}

In this section, we present \Algo/ (\algo/),
a fully distributed algorithm designed to solve Problem~\eqref{eq:bilevel_problem} combining two actions: (i) a learning strategy to estimate the macroscopic representation $\thh(\x)$, and (ii) a hypergradient-based update on the microscopic $x$ to solve Problem~\eqref{eq:upper_problem}.
In the following, we explain each step and the convergence properties of \algo/, while a formal description and a visual representation of our strategy are provided in Algorithm~\ref{alg:algo_nom} and Fig.~\ref{fig:algo_block}, respectively.
It is worth noting that the dimension of the shared quantities in \algo/ does not depend on the agents' number and it scales with the number of sufficient statistics $\dimth$, making our strategy amenable for large-scale systems.
Further, $\dimth$ can be seen as a trade-off between the accuracy of the macroscopic representation and the computational burden.

\subsection{Learning the Macroscopic Representation}

We solve Problem~\eqref{eq:inner_problem} in a distributed way inspired by a gradient tracking strategy~\cite{di2016next,nedic2017achieving} where each agent $i$ maintains a local copy $\yi\in\R^{\dimth}$ of the solution estimate $\y$ to Problem~\eqref{eq:inner_problem} and a local proxy $\ri \in \R^{\dimth}$ of the global quantity $\nabla_2 \g(\x, \y)/N$.
Then, at each iteration, agent $i$ updates its own $\yi$ by performing a consensus step with its neighbors and an approximated gradient descent step, i.e., Equation~\eqref{eq:y_update_algo}, in \algo/
where $\stepy > 0$ is a step-size.
Then, the estimate $\ri$ is updated following a dynamic consensus mechanism (see Equation~\eqref{eq:r_update_algo}). 

\subsection{Macroscopic Optimization via Microscopic Updates}
In a centralized setup, an approach to solve Problem~\eqref{eq:upper_problem} would be to perform a parallel implementation of a projected gradient descent in which each agent $i$ updates its own $\xii$ as
   \begin{align}
      \xitp &= \Proj_{\cCi}\left[\xit - \stepx [\nabla\ell\left(\x\right)]_i\right] 
      \notag\\
      &= \Proj_{\cCi}\left[\xit - \stepx [\nabla\thh\left(\x\right)]_i \nabla \f\left(y\right)\big|_{\y = \thh\left(\x\right)} \right],
      \label{eq:centralized_opt_step}
   \end{align}
where $\stepx > 0$ is a step-size, $\Proj_{\cCi}[\cdot]$ is the projection operator onto the set $\cCi$, and 
$[\cdot]_i$
is an operator extracting the $i$-th row. 
Note that~\eqref{eq:centralized_opt_step} cannot be implemented because of the lack of analytical knowledge of $\nabla\thh(\x)$.
We overcome this issue following a hypergradient-based approach~\cite[Proposition 1]{ji2021bilevel}.
Specifically, we obtain a local representation of $\nabla\thh(\x)$ around the given point $\x$ by applying the implicit function theorem to the first order optimality condition of Problem~\eqref{eq:inner_problem}, i.e., $\nabla_2 \g(\x, \thh(\x)) = 0$.
It follows that
\begin{align}\label{eq:dthh_dx}
   \nabla\thh\left(\x\right) &= - \nabla_{1,2}^2 \g\left(\x,\thh\left(\x\right)\right) \nabla_2^2 \g\left(\x,\thh\left(\x\right)\right)^{-1} 
   \notag\\
   &= - \nabla_{1,2}^2 \g\left(\x,\thh\left(\x\right)\right) \Hess\left(\x,\thh\left(\x\right)\right)^{-1},
\end{align}
where we consider $\Hess(\x,\thh(\x)) \coloneq \nabla_2^2 \g(\x,\thh(\x))$.
However, in our distributed setup, each agent~$i$ cannot access the global quantity $\Hess(\x,\thh(\x))$ since it depends on the microscopic state $\x$ of all agents.
Thus, we then equip each agent with a local proxy $\qi \in \R^{\dimth \times \dimth}$ of $\Hess(\x,\thh(\x))$
which is updated following a dynamic consensus mechanism as in Equation~\eqref{eq:q_update_algo} where $\Hessi(\xii,\yi) \coloneq \nabla_2^2 \gi(\x_i, \y_i)$.
By combining~\eqref{eq:centralized_opt_step} and~\eqref{eq:dthh_dx} with the local proxy $\qi$, we obtain Equation~\eqref{eq:x_update_algo_tilde},
where $\Proj_{\geq \reg} \left[\cdot\right]$ is the projection operator onto the set of symmetric matrices with eigenvalues greater than $\reg>0$.
In detail, for a symmetric matrix $\q\in \R^{\dimth \times \dimth}$, we define $\Proj_{\geq \reg} \left[\q\right]$ as
\begin{align*}
   \Proj_{\geq \reg} \left[\q\right] &\coloneq \Eig\max \left(\reg I_\dimth, \Lambda\right) \Eig\T
   \notag\\
   &= \argmin_{B \geq \reg I} \norm{\q - B}_F^2,
\end{align*}
where $\Eig, \Lambda \in \R^{\dimth \times \dimth}$ are the matrix of eigenvectors and the diagonal matrix of eigenvalues of $\q$, respectively, while the $\max$ operator is applied element-wise (see~\cite[Theorem~2.1]{higham1988computing}).
Then, we derive the final update rule~\eqref{eq:x_update_algo_conv} for $\xii$, by performing a convex combination with the previous iterate $\xit$ with parameter $\conv \in (0,1)$.
The convex combination allows us to arbitrarily modulate the relative speed between the optimization and learning steps.
In particular, as we will show in the analysis, we will use it to impose a proper timescale separation between these two components.

\begin{remark}\label{rem:Inverse_Computation}
   The update rule~\eqref{eq:x_update_algo} requires the computation of $(\Proj_{\geq \reg} [\qit])\inv$ at each $\iter \in \N$, which can be computationally expensive for large $\dimth$.
   A possibility to avoid the explicit computation of the inverse is to solve the linear system $A z = \nabla \f(\yit)$ for $z \in \R^{\dimth}$ and $A = \Proj_{\geq \reg} [\qit]$. 
   Then $z$ can be used in place of $(\Proj_{\geq \reg} [\qit])\inv \nabla \f(\yit)$ (see~\cite{hestenes1952methods,choi2011minres}). 
   \oprocend
\end{remark}

\begin{algorithm}[t]
   \caption{\algo/ -- Agent $i$}
   \label{alg:algo_nom}
   \begin{algorithmic}[0]

      \vspace{0.1cm}

      \For{$\iter = 0, 1, 2, \ldots$}

      \vspace{0.2cm}
      \State \hspace{-0.4cm}\textbf{Upper-level Optimization Update}
      \begin{subequations}
         \label{eq:x_update_algo}
         \begin{align}
            \txit &\!=\! \Proj_{\cCi}\!\left[\xit \!+\! \stepx \nabla_{1,2}^2 \gi(\xit,\yit) \! \left(\Proj_{\geq \reg} \left[\qit\right]\right)\inv \nabla \f\!\left(\yit\right)\right]\!\! \label{eq:x_update_algo_tilde}
            \\
            \xitp &\!=\! \xit + \conv\left( \txit - \xit \right) 
            \label{eq:x_update_algo_conv}
         \end{align}

      \vspace{0.15cm}
      \State \hspace{-0.4cm}\textbf{Lower-level Learning Update}
      \begin{align}\label{eq:y_update_algo}
         \yitp \!=\! \sum_{j\in\cN_i} \!a\du{ij} \yjt \!-\! \stepy \rit
      \end{align}

      \vspace{0.15cm}
      \State \hspace{-0.4cm}\textbf{Dynamic consensus update}
      \begin{align}
         \ritp &\!=\! \sum_{j\in\cN_i}\! a\du{ij} \rjt \!+\! \nabla_2 \gi(\xitp\!, \yitp) \!-\! \nabla_2 \gi(\xit, \yit)\! \label{eq:r_update_algo}
         \\
         \qitp &\!=\! \sum_{j\in\cN_i}\! a\du{ij} \qjt \!+\! \Hessi(\xitp,\yitp) \!-\! \Hessi(\xit,\yit) \label{eq:q_update_algo}
      \end{align}
      \end{subequations}

      \EndFor
   \end{algorithmic}
\end{algorithm}

\suppressfloats[t] 

\subsection{Convergence Properties}
In this section we present the convergence properties of \algo/.
For notational convenience, we rewrite it as %
\begin{subequations}
   \label{eq:compact_sys}   
   \begin{align}
      \!\!\!\xtp &= \xt \!+\! \conv \!\left(\Proj_{\cCi^N}\!\!\left[\xt \!-\! \stepx \Gthgrad\left(\xt\!, \yt\!, \qt\right) \Gfgrad\left(\yt\right)\right] \!- \xt\right)\!\!
      \\
      \!\!\!\ytp &= \adjKron \yt - \stepy \rt
      \\
      \!\!\!\rtp &= \adjKron \rt + \Gggrad\left(\xtp, \ytp\right) - \Gggrad\left(\xt, \yt\right)
      \\
      \!\!\qtp &= \adjKron \qt + \Gghess\left(\xtp,\ytp\right) - \Gghess\left(\xt, \yt\right),
   \end{align}
\end{subequations}
where we define the matrix $\adjKron \coloneq \cA \otimes I_\dimth$ and the vectors
$\yt \!\coloneq\! \col(\yt\du{1}, \dots , \yt\du{N})$, $\rt \coloneq \col(\rt\du{1}, \dots , \rt\du{N})$, and $\qt \coloneq \col(\qt\du{1}, \dots , \qt\du{N})$.
Further, we consider the stacked operators
\begin{align*}
   \Gfgrad\!\left(\y\right) &\coloneq \col\left(\nabla \f\left(\y\du{1}\right), \dots , \nabla \f\left(\y\du{N}\right)\right)
   \notag\\
   \Gbggrad\left(\x, \y\right) &\coloneq \col\left(\nabla_2 \g\left(\x, \y\du{1}\right), \dots , \nabla_2 \g\left(\x, \y\du{N}\right)\right)
   \notag\\
   \Gggrad\!\left(\x, \y\right) \!&\coloneq\! \col\left(\nabla_2 \g\du{1}\left(\x\du{1}, \y\du{1}\right), \dots , \nabla_2 \g\du{N}\left(\x\du{N}, \y\du{N}\right)\right)
   \notag\\
   \Gghess\!\left(\x, \y\right) \!&\coloneq\! \col\left(\Hess_1\left(\x\du{1}, \y\du{1}\right), \dots , \Hess_N\left(\x\du{N}, \y\du{N}\right)\right)
   \notag\\
   \Gthgrad\!\left(\x, \y, \q\right) \!&\coloneq\! 
   -\diag\left(\nabla_{1,2}^2 \g_1\left(\x_{1}, \y_{1}\right) \left(\Proj_{\geq \reg}[\q_{1}]\right)\inv, \dots, \right. 
   \notag\\
   &\left. \hspace{70pt} 
   \nabla_{1,2}^2 \g_N\left(\x_{N}, \y_{N}\right) \left(\Proj_{\geq \reg}[\q_{N}]\right)\inv\right). 
\end{align*}

Let $\state \coloneq (\statex, \statey, \stater, \stateq) \coloneq (\x, \y, \rr, \q)$ and $\1 \coloneq 1_N \otimes I_\dimth$. 
Then, the set of stationary points of Problem~\eqref{eq:bilevel_problem} reads as
\begin{align*}
   \Stat \!\coloneq\! \left\{\left(\statex, \statey\right) \!\in\! \cCi^N \times \R^{N\dimth}\!\mid \right. &\Gbggrad\left(\statex,\statey\right) \!=\! 0,
   \\ 
   &\nabla \ell\left(\statex\right)\T  \left(\statex' \!-\! \statex\right) \geq 0,\ \left.  \forall \statex' \in \cCi^N 
   \right\}\!.
\end{align*}
Further, in order to prescribe the initialization of system~\eqref{eq:compact_sys}, we introduce the set
\begin{align*}
   \Init \coloneq \left\{ \state \in \cCi^N \times \R^{2N\dimth} \times \R^{N\dimth \times \dimth} \mid \right. &\stater = \Gggrad\left(\statex, \statey\right),
   \notag\\
   & \stateq = \Gghess\left(\statex,\statey\right)\left.\right\},
\end{align*}
while the set of equilibria of system~\eqref{eq:compact_sys} associated with the initialization set $\Init$ is defined as
\begin{align*}
   \Equi \!\coloneq\! \left\{\state \!\in\! \Stat \times \R^{N\dimth} \!\times\! \R^{N\dimth \times \dimth} \!\mid \right. 
   &\stater \!=\! \frac{\1\1\T}{N}\Gggrad(\statex, \1\thh(\statex)),
   \\
   &\stateq \!=\! \frac{\1\1\T}{N}\Gghess(\statex,\1\thh(\statex)) \!\!\left.\right\}.
\end{align*}

Now, we are ready to state the convergence properties of \algo/.
\begin{theorem}\label{thm:convergence}
   Let Assumptions~\ref{ass:graph},~\ref{ass:upper_cost}, and~\ref{ass:lower_cost} hold true. 
   Then, for all $\state\ud{0} \in \Init$, %
   there exist $\bstepx, \bstepy, \bconv > 0$ such that for all $\stepx \in (0, \bstepx)$, $\stepy \in (0, \bstepy)$, and $\conv \in (0, \bconv)$, the trajectories of system~\eqref{eq:compact_sys} satisfy
   \begin{align*}
      \lim_{\iter \to \infty} \inf_{\state \in \Equi} \norm{\statet - \state} = 0.
      \eqoprocend
   \end{align*}
\end{theorem}
\noindent
The proof of Theorem~\ref{thm:convergence} is provided in Section~\ref{sec:proof_thm}.
Theorem~\ref{thm:convergence} ensures that the trajectories of system~\eqref{eq:compact_sys} converge to the set $\Equi$ and, thus, that the algorithm solution estimates converge to the set of stationary points of Problem~\eqref{eq:bilevel_problem}.
The proof consists in interpreting system~\eqref{eq:compact_sys} as a two-time-scale system in which $\conv$ acts as small parameter imposing a proper timescale separation between the learning and optimization steps.

We conclude this section by noting that despite the possibility of computing the update rule~\eqref{eq:x_update_algo_tilde} efficiently, see Remark~\ref{rem:Inverse_Computation}, Algorithm~\ref{alg:algo_nom} can be communication-expensive.
Indeed, the update rule~\eqref{eq:q_update_algo} requires each agent $i$ to exchange $\qit \in \R^{\dimth \times \dimth}$ with its neighbors at every iteration, which can be prohibitive for large $\dimth$.
Therefore, in the following section, we present a communication-efficient variant of \algo/. 

\section{\aalgo/: Design and Convergence Properties} \label{sec:aalgo}
\begin{figure}[t]
   \centering
   \vspace{0.1cm}
   \includegraphics[scale=0.84]{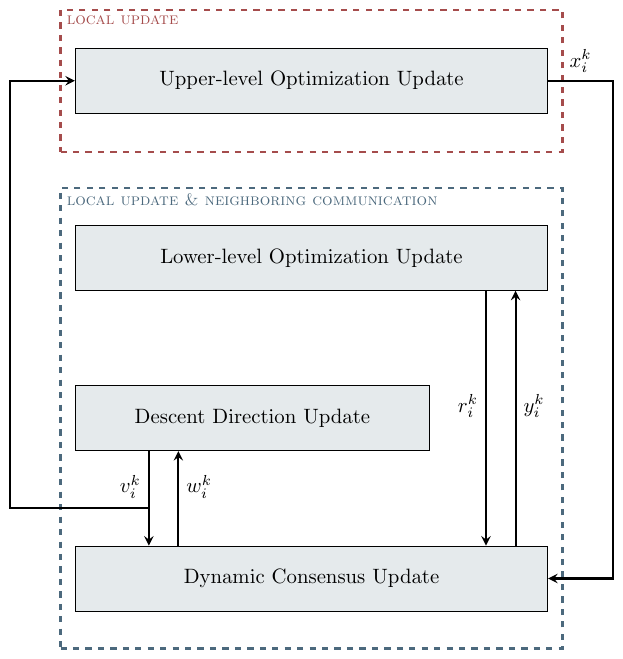}
   \caption{Block diagram representation of \aalgo/}
   \label{fig:aalgo_block}
\end{figure}

In this section we present \AAlgo/ (\aalgo/), a communication-efficient variant of \algo/ that significantly reduces the amount of exchanged quantities from $2\dimth+\dimth^2$ to $4\dimth$ scalar values while preserving the convergence properties of \algo/.
A description of this method is provided in Algorithm~\ref{alg:algo_eff}, while Fig.~\ref{fig:aalgo_block} reports a block diagram representation of it.
In the following, we explain the main differences in the new update rules and we state the convergence properties of \aalgo/.

\begin{algorithm}[t]
   \caption{\aalgo/ -- Agent $i$}
   \label{alg:algo_eff}
   \begin{algorithmic}[0]

      \vspace{0.1cm}

      \For{$\iter = 0, 1, 2, \ldots$}

      \vspace{0.2cm}
      \State \hspace{-0.4cm}\textbf{Upper-level Optimization Update}
      \begin{subequations}
         \label{eq:x_update_algo_eff}
         \begin{align}
            \txit &\!=\! \Proj_{\cCi}\!\left[\xit \!+\! \stepx  \nabla_{1,2}^2 \gi(\xit,\yit) \vit\right] \label{eq:x_update_algo_tilde_eff}
            \\
            \xitp &\!=\! \xit + \conv\left( \txit-\xit  \right)
            \label{eq:x_update_algo_conv_eff}
         \end{align}

      \vspace{0.15cm}
      \State \hspace{-0.4cm}\textbf{Lower-level Learning Update}
      \begin{align}\label{eq:y_update_algo_eff}
         \yitp \!=\! \sum_{j\in\cN_i} \!a\du{ij} \yjt \!-\! \stepy \rit
      \end{align}

      \vspace{0.15cm}
      \State \hspace{-0.4cm}\textbf{Descent direction update}
      \begin{align}\label{eq:v_update_algo_eff}
         \vitp &\!=\! \sum_{j\in\cN_i}\! a\du{ij} \vjt \!-\! \stepv \wit
      \end{align}

      \vspace{0.15cm}
      \State \hspace{-0.4cm}\textbf{Dynamic consensus update}
      \begin{align}
         \ritp &\!=\! \sum_{j\in\cN_i}\! a\du{ij} \rjt \!+\! \nabla_2 \gi(\xitp\!, \yitp) \!-\! \nabla_2 \gi(\xit, \yit)\! \label{eq:r_update_algo_eff}
         \\
         \witp &\!=\! \sum_{j\in\cN_i}\! a\du{ij} \wjt \!+\! \Hessi(\xitp, \yitp) \vitp \!-\! \nabla \f(\yitp)
         \notag\\
         &\hspace{1.9cm}- \Hessi(\xit, \yit) \vit + \nabla \f(\yit) \label{eq:m_update_algo_eff}
      \end{align}
      \end{subequations}

      \EndFor
   \end{algorithmic}
\end{algorithm}

\suppressfloats[t]

\subsection{Estimation of the Descent Direction}
To avoid the direct computation of $\Hess(\x,\thh(\x))\inv$ which led us to the introduction of the local proxy $\qi$ in \algo/, we note that by plugging Equation~\eqref{eq:dthh_dx} into Equation~\eqref{eq:centralized_opt_step}, the update rule for $\xii$ depends on the term $\Hess(\x,\thh(\x))\inv \nabla \f(\y)\big|_{\y = \thh(\x)}$.
Since $\Hess(\x,\thh(\x))$ is a positive definite matrix (see Assumption~\ref{ass:lower_cost}), the evaluation of $\Hess(\x,\thh(\x))\inv \nabla \f(\y)\big|_{\y = \thh(\x)}$ is equivalent to finding the unique solution of the problem
\begin{align} \label{eq:descent_problem}
   \min_{\vv \in \R^{\dimth}} \frac{1}{2} \vv\T \Hess(\x,\thh(\x)) \vv - \nabla \f(\thh(\x))\T \vv. \tag{P5}
\end{align}
By recalling that $\Hess(\x,\thh(\x))\coloneq \frac{1}{N}\sum_{i=1}^N \Hessi(\xii,\thh(\x))$, Problem~\eqref{eq:descent_problem} can be rewritten as a consensus optimization problem.
Namely,
\begin{align} \label{eq:aux_problem}
   \min_{\vv \in \R^{\dimth}} & \frac{1}{N}\sum_{i=1}^N \left(\frac{1}{2} \vv\T \Hessi(\xii,\thh(\x)) \vv - \nabla \f(\thh(\x))\T\vv\right). \tag{P6}
\end{align}
At each iteration $\iter \geq 0$, each agent $i$ updates an estimate $\vit$ of the solution to Problem~\eqref{eq:aux_problem} and a local proxy $\wit$ of the gradient of the global objective function with respect to $\vt$, i.e., $\Hess(\x,\thh(\x))\vt \!-\! \nabla \f(\thh(\x))$.
In detail, $\vit$ is updated by performing a distributed gradient descent step~\eqref{eq:v_update_algo_eff} with stepsize $\stepv > 0$, while,
 $\wit$ follows a dynamic consensus mechanism, i.e., Equation~\eqref{eq:m_update_algo_eff}.
Then, each agent $i$ modifies the update rule~\eqref{eq:x_update_algo_tilde} by replacing $\left(\Proj_{\geq \reg} \left[\qit\right]\right)\inv \nabla \f\!\left(\yit\right)$ with its current estimate $\vit$, obtaining Equation~\eqref{eq:x_update_algo_tilde_eff}.

We conclude this section by noting that the update rules~\eqref{eq:v_update_algo_eff} and~\eqref{eq:m_update_algo_eff} require each agent $i$ to exchange only the vectors $\vit, \wit \in \R^{\dimth}$ with its neighbors.
Thus, avoiding matrix-level communication makes \aalgo/ significantly more communication-efficient than \algo/. 

\subsection{Convergence Properties}
In this section we present the convergence properties of \aalgo/.
As in the previous section, we reformulate the update rules of \aalgo/ in a compact form, i.e.,
\begin{subequations}
   \label{eq:compact_sys_eff}   
   \begin{align}
      \!\!\!\!\xtp &\!=\! \xt \!+\! \conv \!\left(\Proj_{\cCi^N}\!\!\left[\xt \!-\! \stepx \Gphi\!\left(\xt\right) \vt \right]  \!-\! \xt\right)\!\!
      \\
      \!\!\!\!\ytp &\!=\! \adjKron \yt - \stepy \rt
      \\
      \!\!\!\!\vtp &\!=\! \adjKron \vt - \stepv \wt
      \\
      \!\!\!\!\rtp &\!=\! \adjKron \rt \!+\! \Gggrad(\xtp, \ytp) - \Gggrad(\xt, \yt)
      \\
      \!\!\!\!\wtp &\!=\! \adjKron \wt \!+\! \Gv(\xtp,\ytp, \vtp) - \Gv(\xt, \yt, \vt),\!\!
   \end{align}
\end{subequations}
in which we consider the vectors $\vt \coloneq \col(\vt\du{1}, \dots , \vt\du{N})$ and $\wt \coloneq \col(\wt\du{1}, \dots , \wt\du{N})$, and the operators 
\begin{align*}
   \Gphi(\x) &\coloneq -\diag\left(\nabla_{1,2}^2 \g_1(\x_{1},\y_{1}), \dots, \nabla_{1,2}^2 \g_N(\x_{N},\y_{N})\right)
   \notag\\
   \Gv(\x,\y,\vv) &\coloneq \col\left(\Hess\du{1}(\x\du{1},\y\du{1})\vv\du{1} - \nabla \f(\y\du{1}), \dots ,
   \right. \notag\\
   & \left. \hspace{75pt} 
   \Hess\du{N}(\x\du{N},\y\du{N})\vv\du{N} - \nabla \f(\y\du{N})\right).
\end{align*}
Further, let $\stateeff \coloneq \col(\seffx, \seffy, \seffv, \seffr, \seffm) \coloneq \col(\x, \y, \vv, \rr, \w)$, we define 
the set of initial conditions as $\Initeff \subset \cCi^N \times \R^{3 N \dimth}$ 
\begin{align*}
   \Initeff \coloneq \{ \stateeff \in \cCi^N \times \R^{3 N \dimth} \mid \ &\seffr = \Gggrad(\seffx, \seffy), 
   \notag\\
   & \seffm = \Gv(\seffx,\seffy, \seffv) \}.
\end{align*}
and the set of equilibria of system~\eqref{eq:compact_sys_eff} associated with the initial conditions as $\Equieff \subset \Stateff \times \R^{3 N \dimth}$ 
\begin{align*}
   \Equieff &\coloneq\! \left\{\stateeff \in \Stateff \times \R^{3 N \dimth} \mid \right. \seffv = \1 \Hess(\seffx,\thh(\seffx))\inv \nabla \f(\thh(\seffx)),
   \notag\\ 
   &\hspace{3.26cm}\seffr \!=\! \frac{\1\1\T}{N}\Gggrad(\seffx, \1\thh(\seffx)),
   \\
   &\hspace{3.26cm}\seffm \!=\! \frac{\1\1\T}{N}\Gv(\seffx,\1\thh(\seffx), \seffv) \left.\right\}.
\end{align*}

Then, we state the convergence properties of \aalgo/.
\begin{theorem}\label{thm:convergence_eff}
   Let Assumptions~\ref{ass:graph},~\ref{ass:upper_cost}, and~\ref{ass:lower_cost} hold true.
   Then for all $\stateeff\ud0 \in \Initeff$, there exist $\bstepx, \bstepy, \bstepv, \bconveff > 0$ such that for all $\stepx \in (0, \bstepx)$, $\stepy \in (0, \bstepy)$, $\stepv \in (0, \bstepv)$, and $\conv \in (0, \bconveff)$, the trajectories of system~\eqref{eq:compact_sys_eff} satisfy
      \begin{align*}
      \lim_{\iter \to \infty} \inf_{\stateeff \in \Equieff} \norm{\stateefft - \stateeff} = 0.
      \eqoprocend
\end{align*}
\end{theorem}
\noindent
The proof of Theorem~\ref{thm:convergence_eff} is provided in Section~\ref{sec:convergence_eff}.
Analogously to Theorem~\ref{thm:convergence}, Theorem~\ref{thm:convergence_eff} ensures that the trajectories of system~\eqref{eq:compact_sys_eff} converge to the set $\Equieff$ and, thus, that the algorithm solution estimates converge to the set of stationary points of Problem~\eqref{eq:bilevel_problem}. 
Also in this case, the proof relies on tools from system theory based on timescale separation.

\section{\algo/: Convergence Analysis}\label{sec:convergence}

In this section, we theoretically prove Theorem~\ref{thm:convergence}.
Assumptions~\ref{ass:graph}-\ref{ass:lower_cost} hold true through the entire section.

\subsection{Preparatory Results} \label{sec:preparatory}
First, we establish a LaSalle-type convergence result for a generalized projected gradient descent method, whose proof relies on the Moreau envelope of the cost.
This result is instrumental for the proof of Theorem~\ref{thm:convergence}, but the generality of the result makes it of independent interest.
In particular, given a function $\ell: \R^{\dimx} \to \R$ its Moreau envelope is defined as
\begin{align*}
   W(\x) \coloneq \inf_{\y \in \cC} \left(\ell(\y) + \frac{1}{2\stepx} \norm{\y - \x}^2\right).
\end{align*}
\begin{proposition}
   \label{prop:proj_gradient_descent}
   Consider the system
   \begin{align} \label{eq:proj_gradient_descent}
      \xp &= \x + \conv \left(\bar{\x} - \x\right)
   \end{align}
   with $\x \in \R^{\dimx}$, $\stepx > 0$, $\conv \in [0, 1]$, and $\bax(\x) \coloneq \Proj_{\cC}[\x - \stepx \nabla \ell(\x)]$.

   \noindent
   Assume that $\cC\subset \R^{\dimx}$ is a convex and compact set and the  function $\ell: \R^{\dimx} \to \R$ has Lipschitz continuous gradient for all $\x \in \cC$.
   Then, there exists $\bstepx > 0$ such that, for all $\stepx \in (0, \bstepx)$ and $\conv \in [0, 1]$, the following properties hold:
   {
   \renewcommand{\labelenumi}{\roman{enumi}.}   
   \begin{enumerate}
	\item The Moreau envelope $W(\x)$ has Lipschitz continuous gradient on $\cC$ with Lipschitz constant $\Lipmor(\stepx) = \frac{1}{\stepx}$. Further, for all $\x \in \cC$, $\nabla W(\x)$ reads as
	\begin{align*} 
		\nabla W(\x) = \frac{1}{\stepx} \left(\x - \hx(x)\right),
	\end{align*}
   with $\hx(\x) \coloneq {\argmin_{\y \in \cC}} (\ell(\y) + \frac{1}{2\stepx} \norm{\y - \x}^2)$.
	\item The following bound holds for all $\x \in \cC$:
	\begin{align}\label{eq:bound_tx_th}
   	\norm{\bax - \hx} \leq \stepx\Lipell \norm{\x - \hx}.
	\end{align}
	\item The Moreau envelope $W(\x)$ is a LaSalle-type function for system~\eqref{eq:proj_gradient_descent}, i.e., 
	\begin{align}
	   \label{eq:app_moreau:Lyap_decrease}
	   W(\xp) - W(\x) \leq - \conv c_1\norm{\x - \bax(\x)}^2,
	\end{align}
	for all $\x \in \cC$ and some $c_1>0$. 
   \oprocend
   \end{enumerate}
   }%
\end{proposition}
\noindent 
The proof of Proposition~\ref{prop:proj_gradient_descent} is provided in Appendix~\ref{app:proof_prop_proj_gradient_descent}.\\

Now, we proceed by reformulating System~\eqref{eq:compact_sys} in different coordinates.
In detail, we introduce the coordinates $\sm \in \R^{\dimth}$, $\zm \in \R^{\dimth\times\dimth}$,  and $\sort \!\in\! \R^{(N-1)\dimth}$, $\zort \!\in\! \R^{(N-1)\dimth\times\dimth}$ defined by 
\begin{align}\label{eq:change}
	\begin{bmatrix}
      \s\\
      \z
   \end{bmatrix} 
   \!\longmapsto\! 
   \begin{bmatrix}
      \sm\\
      \sort\\
		\zm\\
		\zort\\
	\end{bmatrix} 
   \!\coloneq \!
   \begin{bmatrix}
		\frac{\1\T}{N} & 0\\
		\Rmat\T & 0 \\
      0 & \frac{\1\T}{N}\\
      0 & \Rmat\T\\
	\end{bmatrix}
   \!
   \begin{bmatrix}
      \rr - \Gggrad(\x, \y) \\
      \q - \Gghess(\x,\y)\\
   \end{bmatrix}, 
\end{align}
with $\Rmat \in \R^{N\dimth \times (N-1)\dimth}$, such that $\Rmat\T \1 = 0$ and $\Rmat\T \Rmat = I$. 
In light of Assumption~\ref{ass:graph}, it holds $\1\T \adjKron = \1\T$ and $\adjKron\1 = \1$.
Hence, by observing~\eqref{eq:change}, we obtain %
\begin{align*}
   \smtp &= \smt, \qquad \zmtp = \zmt,
\end{align*}
leading to $\smt = \sm\ud{0}$ and $\zmt = \zm\ud{0}$ for all $\iter\in\N$. 
Further, the initialization imposed in Theorems~\ref{thm:convergence} and~\ref{thm:convergence_eff} implies $\sm\ud{0} = 0_{\dimth}$ and $\zm\ud{0} = 0_{\dimth \times \dimth}$.
Thus, from now on, we will neglect the $(\smt,\zmt)$-dynamics.
Hence, with these new coordinates at hand, we first rewrite System~\eqref{eq:compact_sys} as
\begin{subequations}
   \label{eq:compact_sys_causal_no_mean}  
   \begin{align}
      \!\!\xtp &\!=\! \xt \!+\! \conv \left(\Proj_{\cCi^N}\!\left[\xt 
               \right.
               \right.
      \notag\\
      &\hspace{9pt} \left.\left. 
      - \stepx \Gthgrad(\xt, \Rmat \zortt \!+\! \Gghess(\xt,\yt)) \Gfgrad(\yt)\right]
          - \xt\right) \label{eq:x_update_causal}
      \\
      \!\!\ytp &\!=\! \adjKron \yt - \stepy \left(\Rmat \sortt \!+\! \Gggrad(\xt, \yt)\right) \label{eq:y_update_causal}
      \\
      \!\!\sorttp &\!=\! \Rmat\T\adjKron\Rmat \sortt \!+\! M \Gggrad(\xt, \yt) \label{eq:s_update_causal}
      \\
      \!\!\zorttp &\!=\! \Rmat\T\adjKron\Rmat\zortt \!+\! M \Gghess(\xt,\yt), \label{eq:z_update_causal}
   \end{align} 
\end{subequations}
in which we consider $M \coloneq \Rmat\T (\adjKron - I)$.
System~\eqref{eq:compact_sys_causal_no_mean} enjoys two properties.
First, $\conv \in (0,1)$ allows us to arbitrarily slow down subsystems~\eqref{eq:x_update_causal}. %
Second, the equilibria of subsystems~\eqref{eq:y_update_causal}-\eqref{eq:z_update_causal} are parametrized respectively in $\x$ by the function $\h : \R^{\dimx} \to \R^{(2 N -1)\dimth} \times \R^{(N-1)\dimth \times \dimth}$ defined as 
\begin{align*}
   \h(\x) &\!\coloneq\! \col\left(\1\thh(\x), -\Rmat\T\Gggrad(\x, \1\thh(\x)), -\Rmat\T\Gghess(\x,\1\thh(\x))\right)\!.
\end{align*} 
In light of these two properties, System~\eqref{eq:compact_sys_causal_no_mean} can be interpreted as a two-time scale system, for which we identify \emph{fast} and \emph{slow} subsystems.
In detail, the $(\y, \sort, \zort)$-dynamics are the fast dynamics, while the $\x$-dynamics is the slow one.
We analyze them separately.

We start with the so-called \emph{boundary layer system} obtained by treating the slow variable $\x$ as a constant parameter and considering the $(\y, \sort, \zort)$-error dynamics with respect to the corresponding equilibrium point $\h(\x)$.
To describe this auxiliary system, let us compactly rewrite the fast dynamics~\eqref{eq:y_update_causal}-\eqref{eq:z_update_causal}. 
To this end, let us introduce $\stateF \coloneq \col(\y, \sort, \zort)$ to compactly represent the fast state and $\dynF : \R^{\dimx} \times \R^{(2 N - 1)\dimth} \times \R^{(N-1)\dimth \times \dimth} \to \R^{(2 N - 1)\dimth} \times \R^{(N-1)\dimth \times \dimth}$ to compactly represent the fast dynamics.
Namely, with this notation, Subsystem~\eqref{eq:y_update_causal}-\eqref{eq:z_update_causal} with a fixed $\x$ corresponds to
\begin{align*}
   \stateFtp =\dynF(\x, \stateFt). 
\end{align*}

Then, consider the error coordinates %
\begin{align*}
   \tstateF \coloneq \begin{bmatrix}
      \tstateF_1\\
      \tstateF_2\\
      \tstateF_3
   \end{bmatrix}
   \coloneq \begin{bmatrix}
      \stateF_1\\
      \stateF_2\\
      \stateF_3
   \end{bmatrix} - \h(\x). 
\end{align*}
The boundary layer system reads as
\begin{align*}
   \tstateFtp = \dynF(\x, \tstateFt + \h(\x)) - \h(\x).
\end{align*}
More explicitly, it can be shown that it enjoys a cascade structure, namely, it can be rewritten as
\begin{subequations}\label{eq:err_boundary_layer}
   \begin{align}
      \begin{bmatrix}
         \tstateFtp_1 
         \\
         \tstateFtp_2 
      \end{bmatrix} &= \fgt(\x, \tstateFt_1,\tstateFt_2)
      \label{eq:GT} 
      \\
      \tstateFtp_3 &= \Rmat\T A \Rmat \tstateFt_3 + \drift(\x, \tstateFt_1),
      \label{eq:dynamic_consensus}
   \end{align}
\end{subequations}
where $\fgt: \cCi^N \times \R^{(2N-1)\dimth} \to \R^{(2N-1)\dimth}$ denotes the state transition function of the $(\tstateF_1,\tstateF_2)$-dynamics, while $\drift: \cCi^N \times \R^{(N-1)\dimth} \to \R^{(N-1)\dimth \times \dimth}$ captures the coupling between the two subsystems due to the drift of $\tstateFt_1$, namely 
   \begin{align*}
      \fgt(\x,\tstateFt_1,\tstateFt_2) &\!\coloneq\! 
      \begin{bmatrix}
         \adjKron \tstateFt_1 \!-\! \stepy \!\left(\Rmat\tstateFt_2 \!+\! \Gggrad(\x,\tstateFt_1 \!+\! \1\thh(\x))\right)  
         \\
         \Rmat\T \!\adjKron\Rmat \tstateFt_2 + M \Gggrad(\x,\tstateFt_1 \!+\! \1\thh(\x))
      \end{bmatrix}
      \notag\\
      &\hspace{10pt}+
      \begin{bmatrix}
         \stepy I\\
         -M
      \end{bmatrix}
      \Gggrad(\x,\1\thh(\x))
      \\
      \drift(\x,\tstateFt_1) &\!\coloneq \! M \big(\Gghess(\x, \tstateFt_1 \!+\! \1\thh(x)) \!-\! \Gghess(\x, \1\thh(x))\big).
   \end{align*}%
Let $\col(\tstateF_1^+, \tstateF_2^+) \coloneq \fgt(\x, \tstateF_1, \tstateF_2)$.
The next Lemma ensures semi-global exponential stability of the origin of the Subsystem~\eqref{eq:GT}.
\begin{lemma}\label{lem:GT_semiglobally_exp_stable}
   There exists $\LyapF_1 : \R^{N\dimth} \times \R^{(N - 1)\dimth} \to \R$ such that, for all $\tstateF_1 \in \R^{N\dimth}$, $\tstateF_2 \in \R^{(N - 1)\dimth}$, there exists $\bstepy>0$ such that, for all $\stepy \in (0, \bstepy)$, it holds
   \begin{subequations}
      \label{eq:lyapunov_GT}   
      \begin{align}
         &a_1 \norm{\begin{bmatrix}
            \tstateF_1\\
            \tstateF_2
         \end{bmatrix}}^2 \leq \LyapF_1(\tstateF_1,\tstateF_2) \leq a_2 \norm{\begin{bmatrix}
            \tstateF_1\\
            \tstateF_2
         \end{bmatrix}}^2
         \label{eq:GT_bounds}
         \\
         &\LyapF_1(\tstateF_1^+,\tstateF_2^+) - \LyapF_1(\tstateF_1,\tstateF_2) \leq -\bconst \norm{\begin{bmatrix}
            \tstateF_1\\
            \tstateF_2
         \end{bmatrix}}^2
         \label{eq:semiglogal_GT_inequality}
         \\
         &|\LyapF_1(\tstateF_1,\tstateF_2) \!-\! \LyapF_1(\tstateF_1',\tstateF_2')| \!\leq\! a_4 \!\norm{\begin{bmatrix}
            \tstateF_1 \!-\! \tstateF_1'\\
            \tstateF_2 \!-\! \tstateF_2'
         \end{bmatrix}}\!
         \left(\norm{\begin{bmatrix}
            \tstateF_1\\
            \tstateF_2
         \end{bmatrix}} \!+\! \norm{\begin{bmatrix}
            \tstateF_1'\\
            \tstateF_2'
         \end{bmatrix}}\right)\!\!,
         \label{eq:GT_lip}
      \end{align}
   \end{subequations}
   for all $\x \in \cCi^N$, all $(\tstateF_1',\tstateF_2') \in \R^{N\dimth} \times \R^{(N - 1)\dimth}$, and some $a_1, a_2, \bconst, a_4 > 0$.
   \oprocend
\end{lemma}
\noindent
The proof of Lemma~\ref{lem:GT_semiglobally_exp_stable} is provided in Appendix~\ref{sec:proof_GT_semiglobally_exp_stable}.
At this point, let us consider the following definition
\begin{align*}
   \norm{\tstateF} \coloneq \norm{\begin{bmatrix}\tstateF_1\\\tstateF_2\end{bmatrix}} + \norm{\tstateF_3}_F,
\end{align*}
where to not overload the notation, we use the same symbol $\norm{\cdot}$ to denote both the Euclidean norm of the vector $\col(\tstateF_1,\tstateF_2)$ and the norm of $\tstateF$.
We proceed to ensure semi-global exponential stability of the origin for~\eqref{eq:err_boundary_layer}.
\begin{lemma}\label{lem:lyapunov_boundary_layer}
   There exists $\LyapF : \R^{(2 N - 1)\dimth} \times \R^{(N-1)\dimth \times \dimth} \to \R$ such that, for all $\tstateF, \tstateF' \!\in\! \R^{(2 N - 1)\dimth} \times \R^{(N-1)\dimth \times \dimth}$, there exists $\bstepy>0$ such that, for all $\stepy \in (0, \bstepy)$, it holds
   \begin{subequations}
      \label{eq:lyapunov_boundary_layer}   
      \begin{align}
         &\bi \|\tstateF\|^2 \leq \LyapF(\tstateF) \leq \bb \|\tstateF\|^2
         \label{eq:lyapunov_boundary_layer_1}   
         \\
         &\LyapF(\dynF(\x, \tstateF + \h(\x))- \h(\x)) - \LyapF(\tstateF) \leq -\bbb \|\tstateF\|^2
         \label{eq:lyapunov_boundary_layer_2}   
         \\
         &|\LyapF(\tstateF) - \LyapF(\tstateF')| \leq \bbbb \|\tstateF - \tstateF'\|\left(\|\tstateF\| + \|\tstateF'\|\right),
         \label{eq:lyapunov_boundary_layer_3}   
      \end{align}
   \end{subequations}
   for all $\x \in \cCi^N$ and some $\bi,\bb,\bbb,\bbbb > 0$.
   \oprocend
\end{lemma} 
\noindent
The proof of Lemma~\ref{lem:lyapunov_boundary_layer} is provided in Appendix~\ref{sec:proof_lyapunov_boundary_layer}.
Then, we study the so-called \emph{reduced system}, i.e., the auxiliary system obtained by plugging $\stateFt = \h(\xt)$ in the $\x$-dynamics, namely
\begin{align}\label{eq:reduced}
   \xtp = \xt + \conv \left(\bax(\xt) - \xt\right),
\end{align}
in which $\bax(\xt) \coloneq \Proj_{\cCi^N}[\xt - \stepx \nabla \thh(\xt) \nabla \f\left(\y\right)|_{\y = \thh(\xt)}]$.
Notably, system~\eqref{eq:reduced} corresponds to the ideal $\x$-update~\eqref{eq:centralized_opt_step}.
Note that Equation~\eqref{eq:reduced} is a generalized iteration of the projected gradient descent method.
In particular, when $\conv = 1$, system~\eqref{eq:reduced} reduces to the standard projected gradient descent method.
Next, we ensure LaSalle-type convergence for system~\eqref{eq:reduced}.
\begin{lemma}\label{lem:lyapunov_reduced}
   There exist a radially unbounded andcontinuous function $\LyapS \!:\! \R^{\dimx} \!\to\! \R$ and $\bstepx > 0$ such that, for all $\stepx \in (0, \bstepx)$, it holds
   \begin{subequations}
      \label{eq:lyapunov_reduced}
      \begin{align}
         \!\LyapS(\x + \conv (\bax(\x) - \x)) - \LyapS(\x) &\leq - \conv \ci \norm{\x \!-\! \bax(\x)}^2
         \label{eq:lyapunov_reduced_decrease}\!\\
         \norm{\nabla \LyapS(\x)} &\leq \cc \norm{\x - \bax(\x)}
         \label{eq:lyapunov_reduced_nabla_bound}\\
         \norm{\nabla \LyapS(\x) - \nabla \LyapS(\x')} &\leq \ccc \norm{\x - \x'},
         \label{eq:lyapunov_reduced_lip}
      \end{align}
   \end{subequations}
   for all $\x,\x' \in \cCi^N$, $\conv \in (0, 1)$, and some $\ci,\cc,\ccc > 0$.
   \oprocend
\end{lemma}
\noindent
The proof of Lemma~\ref{lem:lyapunov_reduced} is provided in Appendix~\ref{sec:proof_lyapunov_reduced}.

\subsection{Proof of Theorem~\ref{thm:convergence}}
\label{sec:proof_thm}

The proof consists of studying the two-time-scale system~\eqref{eq:compact_sys_causal_no_mean} by applying Theorem~\ref{thm:semi_global_lasalle} (cf. Appendix~\ref{sec:SP}). 
In particular, we must verify three conditions.
First, the local Lipschitz continuity of the dynamics and the equilibrium function $\h(x)$ is guaranteed by Assumptions~\ref{ass:upper_cost} and~\ref{ass:lower_cost}.
Second, the existence of a Lyapunov function proving exponential stability of the origin for the boundary-layer system~\eqref{eq:err_boundary_layer} is guaranteed by Lemma~\ref{lem:lyapunov_boundary_layer}.
Third, the existence of a LaSalle-type function for the reduced system~\eqref{eq:reduced} and some interconnection constraints are guaranteed by Lemma~\ref{lem:lyapunov_reduced}.
Then, we are in a position to apply Theorem~\ref{thm:semi_global_lasalle} which ensures that there exists a radially unbounded $\LyapTot: \R^{\dimx} \times \R^{(2N-1)\dimth} \times \R^{(N-1)\dimth \times \dimth} \to \R$, with the property that for all $(\x\ud{0}, \stateF\ud{0}) \in \cCi^N \times \R^{(2N-1)\dimth} \times \R^{(N-1)\dimth \times \dimth}$, there exists
$\bconv \in (0, 1)$ such that for all $\conv \in (0, \bconv)$, there exists $\psi(\dd) > 0$, such that it holds
\begin{align*}
   &\LyapTot(\x\ud{+}, \stateF\ud{+} - \h(\x\ud{+})) \!-\! \LyapTot(\x, \stateF - \h(\x)) 
   \notag\\
   &
   \leq - \psi(\dd) (\|\x\!-\! \bax(\x)\|^2 \!+\! \|\stateF - \h(\x)\|^2),
\end{align*}
where $(\x\ud{+}, \stateF\ud{+})$ is the update along~\eqref{eq:compact_sys_causal_no_mean} obtained from $(\x,\stateF)$.
We proceed by applying the LaSalle's Invariance Principle for discrete-time systems~\cite[Theorem~3.7]{ge2011invariance} stating that the trajectories of~\eqref{eq:compact_sys_causal_no_mean} converge to the largest invariant set $\cM \subset \cCi^N \times \R^{(2N-1)\dimth} \times \R^{(N-1)\dimth \times \dimth}$ contained in $E\coloneq \{(\x, \stateF) \in \cCi^N \times \R^{(2N-1)\dimth} \times \R^{(N-1)\dimth \times \dimth} \mid \x = \bax(\x), \stateF = \h(\x)\}$.
We conclude the proof by noting that $\cM \equiv E$ and that the set $E$ is equivalent to the set of stationary points of~\eqref{eq:centralized_opt_step}.
In particular, the condition $\stateF = \h(\x)$ is equivalent to $\statey \!=\! \1\thh(\statex)$, $\stater \!=\! \frac{\1\1\T}{N}\Gggrad(\statex, \1\thh(\statex))$ and $\stateq \!=\! \frac{\1\1\T}{N}\Gghess(\statex, \1\thh(\statex), \1\vstar(\statex))$ after the change of coordinates~\eqref{eq:change}, while the condition $\x = \bax(\x)$ is equivalent to the variational inequality~\eqref{eq:centralized_opt_step}.

\section{\aalgo/: Convergence} \label{sec:convergence_eff}
In this section, we theoretically analyze the convergence of \aalgo/ by proving Theorem~\ref{thm:convergence_eff}.
We follow the same line of argument used in the proof of Theorem~\ref{thm:convergence}.
Assumptions~\ref{ass:graph}-\ref{ass:lower_cost} hold true through the entire section.

\subsection{Preparatory Results}
As we did in Section~\ref{sec:preparatory}, we rewrite System~\eqref{eq:compact_sys_eff} in more suitable coordinates.
Namely, we introduce $\nm \in \R^{\dimth}$  and $\nort \in \R^{(N-1)\dimth}$ defined by 
\begin{align}\label{eq:change_2}
	\begin{bmatrix}
      \s\\
      \nn
   \end{bmatrix} 
   \!\longmapsto\! 
   \begin{bmatrix}
      \sm\\
      \sort\\
		\nm\\
		\nort\\
	\end{bmatrix} 
   \!\coloneq \!
   \begin{bmatrix}
		\frac{\1\T}{N} & 0\\
		\Rmat\T & 0 \\
      0 & \frac{\1\T}{N}\\
      0 & \Rmat\T
	\end{bmatrix}
   \!
   \begin{bmatrix}
      \rr - \Gggrad(\x, \y) \\
      \w - \Gv(\x, \y, \vv)
   \end{bmatrix}, 
\end{align}
Analogously to the previous section, we can neglect the $(\sm,\nm)$-dynamics and we can rewrite System~\eqref{eq:compact_sys_eff} as
\begin{subequations}
   \label{eq:compact_sys_eff_causal_no_mean}
   \begin{align}
      \xtp &= \xt + \conv \left( \Proj_{\cCi^N}\left[\xt - \stepx \Gphi(\xt) \vt \right]-\xt \right) \label{eq:x_update_causal_eff}
      \\
      \ytp &= \adjKron \yt - \stepy \left(\Rmat \sortt + \Gggrad(\xt, \yt)\right) \label{eq:y_update_causal_eff}
      \\
      \vtp &= \adjKron \vt - \stepv \left(\Rmat \nortt + \Gv(\xt, \yt, \vt)\right) \label{eq:v_update_causal_eff}
      \\
      \sorttp &= \Rmat\T\adjKron\Rmat \sortt + M \Gggrad(\xt, \yt) \label{eq:s_update_causal_eff}
      \\
      \norttp &= \Rmat\T\adjKron\Rmat\nortt + M \Gv(\xt, \yt, \vt). \label{eq:n_update_causal_eff}
   \end{align}
\end{subequations}
We interpret System~\eqref{eq:compact_sys_eff_causal_no_mean} as a two-time scale system, in which the $(\y, \vv, \sort, \nort)$-dynamics are the fast dynamics, while the $\x$-dynamics is the slow one.
As before, timescale separation can be imposed by $\conv \in (0, 1)$, while
the equilibria of the fast subsystems are parametrized in $\x$ by the function $\heff : \R^{\dimx} \to \R^{(3N - 2) \dimth}$ defined as
\begin{align*}
   \heff(\x) \coloneq \col\big(&\1\thh(\x), \1\vstar(\x),
   -\Rmat\T\Gggrad\left(\x, \1\thh(\x)\right),
   \\\notag
   &\left.-\Rmat\T\Gv\left(\x, \1\thh(\x), \1\vstar(\x)\right)\right),
\end{align*}
where $\vstar(\x) \coloneq \frac{1}{N} \Hess(\x, \thh(\x))\inv \nabla \f(\thh(\x))$.
We continue the proof analyzing separately the boundary layer system and the reduced system associated to~\eqref{eq:compact_sys_eff_causal_no_mean}.
Let $\seffF \coloneq \col(\y, \vv, \sort, \nort)$ and $\dynseffF : \R^{\dimx} \times \R^{(4N - 2)\dimth} \to \R^{(4N - 2)\dimth}$ be such that $\seffFtp = \dynseffF(\x, \seffFt)$.
The boundary layer system reads as
\begin{align}\label{eq:boundary_layer_eff}
   \tseffFtp = \dynseffF(\x, \tseffFt + \heff(\x)) - \heff(\x),
\end{align}
where we considered $\tseffF \coloneq \col(\tseffF_1, \tseffF_2, \tseffF_3, \tseffF_4) \coloneq \seffF - \heff(\x)$.
In the next lemma, we ensure semi-global exponential stability of the origin for~\eqref{eq:boundary_layer_eff}.
\begin{lemma}\label{lem:lyapunov_boundary_layer_eff}
   There exists $\LyapeffF : \R^{(2 N - 1)\dimth} \times \R^{(N-1)\dimth \times \dimth} \to \R$ such that, for all $\tseffF, \tseffF' \!\in\! \R^{(2 N - 1)\dimth} \times \R^{(N-1)\dimth \times \dimth}$, there exists $\bstepy>0$ such that, for all $\stepy \in (0, \bstepy)$, it holds
   \begin{subequations}
      \label{eq:lyapunov_boundary_layer_eff}   
      \begin{align}
         &\e \|\tseffF\|^2 \leq \LyapeffF(\tseffF) \leq \ee \|\tseffF\|^2
         \label{eq:lyapunov_boundary_layer_eff_1}   
         \\
         &\LyapeffF(\dynseffF(\x, \tseffF + \heff(\x))- \heff(\x)) - \LyapeffF(\tseffF) \leq -\eee \|\tseffF\|^2
         \label{eq:lyapunov_boundary_layer_eff_2}   
         \\
         &|\LyapeffF(\tseffF) - \LyapeffF(\tseffF')| \leq \eeee \|\tseffF - \tseffF'\|\left(\|\tseffF\| + \|\tseffF'\|\right),
         \label{eq:lyapunov_boundary_layer_eff_3}   
      \end{align}
   \end{subequations}
   for all $\x \in \cCi^N$ and some $\e,\ee,\eee,\eeee > 0$.
   \oprocend
\end{lemma} 
\noindent
The proof of Lemma~\ref{lem:lyapunov_boundary_layer_eff} is provided in Appendix~\ref{sec:proof_lyapunov_boundary_layer_eff}.
On the other hand, we note that the reduced system is identical to the one obtained in the proof of Theorem~\ref{thm:convergence}, namely~\eqref{eq:reduced}.
Thus, the LaSalle-type convergence guaranteed by Lemma~\ref{lem:lyapunov_reduced} can be directly applied also to the reduced system associated to~\eqref{eq:compact_sys_eff_causal_no_mean}.

\subsection{Proof of Theorem~\ref{thm:convergence_eff}}
The proof consists of studying the two-time-scale system~\eqref{eq:compact_sys_eff_causal_no_mean} and follows the same line of argument used in the proof of Theorem~\ref{thm:convergence} to apply Theorem~\ref{thm:semi_global_lasalle}.
The difference in this case is that the Lyapunov function for the boundary layer system is $\LyapeffF(\tseffF)$ (cf. Lemma~\ref{lem:lyapunov_boundary_layer_eff}).

\section{Numerical Simulations} \label{sec:simulations}
In this section, we numerically test the performance of both \algo/ and \aalgo/ on a multi-robot setup. 
We consider a density control problem in which $N=100$ %
robots want to organize themselves to cover a desired space density. 
We define $\cCi \coloneq [-1, 1] \times [-1, 1]$ and we choose the microscopic state $\xii \in \R^2$ of each robot as its position for all $i \in \cI$.
We select the sufficient statistics necessary to describe the density of the robots in space $\p(\cdot, \thh(x))$ as the Legendre polynomials $\Polyi: \R \to \R$ up to order $\orderLebesgue = \orderLebesgueVal$ (see~\cite{lima2022lecture}), namely
\begin{align*}
   \Polyi(\cs) \coloneq  \tfrac{1}{i}\left(\left(2 i - 1\right) \cs \Polyim - \left(i - 1\right) \Polyimm\right), \quad  i \geq 2,
\end{align*}
with $\Poly_{0}(\cs) \!=\! 1$ and $\Poly_{1}(\cs) \!=\! \cs$.
Then, we define $\phi(\cs) \in \R^{\dimth}$ as
\begin{align*}
   \phi(\cs) = \vect[\bPoly(\cs_1) \otimes \bPoly(\cs_2)],  
\end{align*}
with $\bPoly(\cs) \!\coloneq\! \col(\Poly_{0}(\cs), \dots, \Poly_{\orderLebesgue}(\cs))$ and $\vect[\cdot]$ as the vectorization operator.
The cost function $\f$ is defined as the unnormalized Kullback-Leibler divergence between $\p(\cdot, \thh(\x))$ and a desired density $\pstar$, i.e.,
\begin{align}\label{eq:Kullback_Leibler}
   \f\!\left(\thh(\x)\right) \!=\!\! \int_{\cCi} \!&\p\!\left(\cs, \thh(\x)\right) \ln\! \left(\!\frac{\p\!\left(\cs, \thh(\x)\right)}{\pstar(\cs)}\!\right) \!-\! \p\!\left(\cs, \thh(\x)\right) 
   \!+\!  \pstar(\cs) \de \cs.
\end{align}
We point out that~\eqref{eq:Kullback_Leibler} is a statistical distance between the density of the robots in space $\p(\cdot, \thh(\x))$ and the desired $\pstar$.
Hence, the minimization of $\f$ corresponds to driving the robot density $\p(\cdot, \thh(\x))$ to match the desired $\pstar$.
\begin{figure}[htpb]
   \centering
   \includegraphics[scale=0.6]{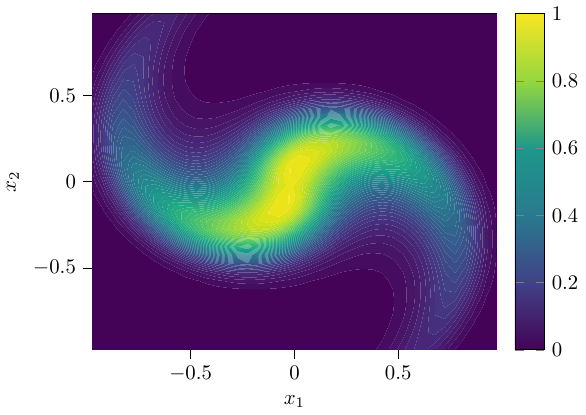}
   \caption{Desired density $\pstar$.}
   \label{fig:p_star}
\end{figure}

To estimate the macroscopic state, we rely on Noise-Contrastive Estimation (NCE)~\cite{gutmann2010noise, gutmann2012noise}.
In particular, we consider the unnormalized exponential model
\begin{align}\label{eq:unnormalized_model}
   \p(\cs, \y) \coloneq e^{\y\T \phi(\cs)},
\end{align}
where the first component of $\phi$ is the constant function.
With this choice, NCE allows us to estimate the parameters $\y$ without explicitly computing the normalization constant, which would require integrating over the entire space $\cCi$.
Indeed, the first component of $\y$ plays the role of the (negative) log-normalization constant and is estimated together with the other parameters, without evaluating any integral over $\cCi$.
As noise density, we choose the uniform distribution over $\cCi$, i.e., $\pn(\cs) \coloneq 1/\mathrm{vol}(\cCi)$ for all $\cs \in \cCi$.
Each agent $i$ draws $\beta = 100$ noise samples $\hat{\cs}_{i1}, \dots, \hat{\cs}_{i\beta} \in \cCi$ from $\pn$ once, at the beginning of the algorithm, and keeps them fixed, while its data sample is its own microscopic state $\xii$.
Let $\sigma(t) \coloneq 1/(1+e^{-t})$ be the logistic function and define the log-ratio
\begin{align*}
   G(\cs, \y) \coloneq \y\T\phi(\cs) - \ln \pn(\cs) - \ln \beta,
\end{align*}
so that $\sigma(G(\cs,\y))$ is the posterior probability of $\cs$ being a data sample rather than a noise sample.
Then, the local lower-level cost of agent $i$ is the regularized NCE loss
\begin{align}\label{eq:NCE_loss}
   \gi(\xii, \y) \coloneq &\frac{1}{1+\beta}\bigg[
   - \ln \sigma\big(G(\xii, \y)\big)
   \notag\\
   &- \sum_{j=1}^{\beta} \ln\Big(1 - \sigma\big(G(\hat{\cs}_{ij}, \y)\big)\Big)
   + \frac{\bar{\reg}}{2}\norm{\y}^2 \bigg],
\end{align}
with $\bar{\reg} > 0$ as the regularization parameter.

Further, the evaluation of~\eqref{eq:Kullback_Leibler} is done through numerical integration by discretizing the set $\cCi$ in a grid of equally spaced points with discretization step $\Delta \cs = \dcVal$. 
The initial conditions $\xii^{0}$ and $\yi^{0}$ are sampled from a uniform and a normal distribution, respectively, for all $i \in \cI$.
For the communication graph $\cG$, we consider an \er/ graph with edge probability $\pgraph = \pgraphVal$.
Table~\ref{tab:sim_parameters} summarizes the simulation parameters.
\newcommand{\thick}{0.8pt}
\begin{table}[htb]
   \centering
   \setlength{\tabcolsep}{15pt}
   \renewcommand{\arraystretch}{1.5}
   \begin{tabular}{c|c|c}
      \noalign{\hrule height \thick}
      Parameter & \algo/ & \aalgo/ \\
      \noalign{\hrule height \thick}
      $\stepx$ & $3 \cdot 10^{-4}$ & $10^{-4}$ \\
      $\stepy$ & $0.1$ & $0.1$ \\
      $\stepv$ & - & $0.5$ \\
      $\bar{\reg}$ & $0.1$ & $0.1$ \\
      $\conv$ & $0.01$ & $0.01$ \\
      $\beta$ & $100$ & $100$ \\
      \noalign{\hrule height \thick}
   \end{tabular}
   \caption{Simulation parameters.}
   \label{tab:sim_parameters}
\end{table}

\begin{figure}[htb]
   \centering \hspace{-10pt}
   \subfloat[][]{\label{fig:descent_lower}\includegraphics[scale=0.7]{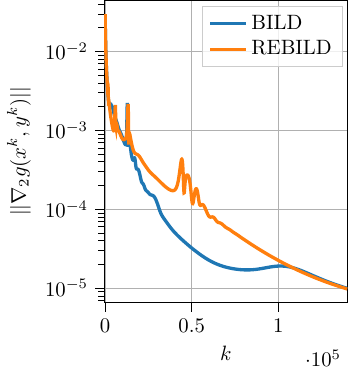}} \ 
   \subfloat[][]{\label{fig:descent_upper}\includegraphics[scale=0.7]{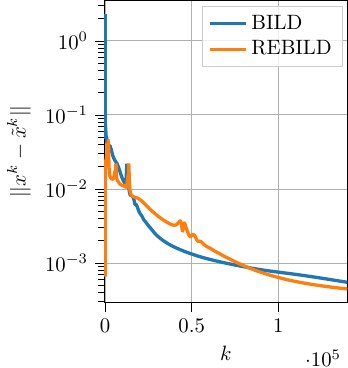}} 
   \caption{Evolution of (a) $\|\nabla_2 \g(\xt, \yt)\|$ and (b) $\|\txt - \xt\|$.}
   \label{fig:descent}
\end{figure}

\begin{figure}[!h]
   \centering \hspace{-10pt}
   \subfloat[][]{\label{fig:tracker_hess}\includegraphics[scale=0.7]{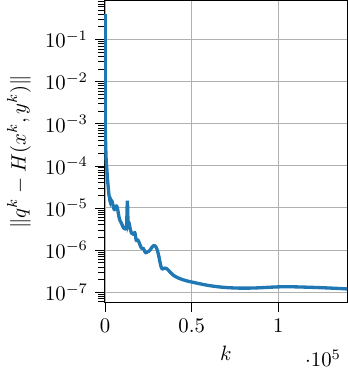}} \ 
   \subfloat[][]{\label{fig:descent_aux}\includegraphics[scale=0.7]{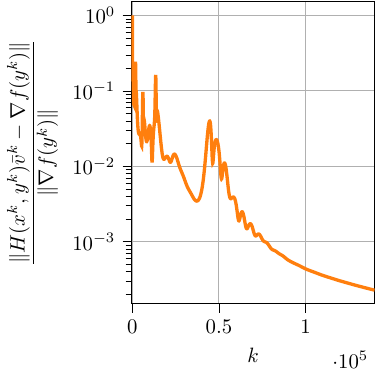}}
   \caption{Evolution of (a) $\|\qt -  \Hess(\xt,\yt)\|$ for \algo/ and (b) $\|\Hess(\xt,\yt)\bar{\vv}^{\iter} - \nabla \f(\yt)\|/\|\nabla \f(\yt)\|$ for \aalgo/.}
   \label{fig:tracker_hess_descent_aux}
\end{figure}

For both algorithms, Fig.~\ref{fig:descent_lower} shows the evolution of $\norm{\nabla_2 \g(\xt, \yt)}$, while Fig.~\ref{fig:descent_upper} presents the evolution of $\norm{\txt - \xt}$, where $\txt \coloneq \col(\txt_{1}, \dots, \txt_{N})$.
Then in Fig.~\ref{fig:tracker_hess} we report the evolution of $\|\qt - \Hess(\xt,\yt)\|$ for \algo/ and in Fig.~\ref{fig:descent_aux} the evolution of the relative residual $\|\Hess(\xt,\yt)\bar{\vv}^{\iter} - \nabla \f(\yt)\|/\|\nabla \f(\yt)\|$ for \aalgo/, where $\bar{\vv}^{\iter} \coloneq \frac{1}{N}\sum_{i=1}^{N}\vit$. 

\begin{figure*}[t]
	\centering
	\setlength{\tabcolsep}{2pt}
	\newcommand{\frameimg}[1]{\raisebox{-0.5\height}{\includegraphics[width=0.23\linewidth]{#1}}}
	\newcommand{\rowlabel}[1]{\raisebox{-0.5\height}{\rotatebox{90}{\small #1}}}
	\begin{tabular}{ccccc}
		\rowlabel{(a) \algo/} &
		\frameimg{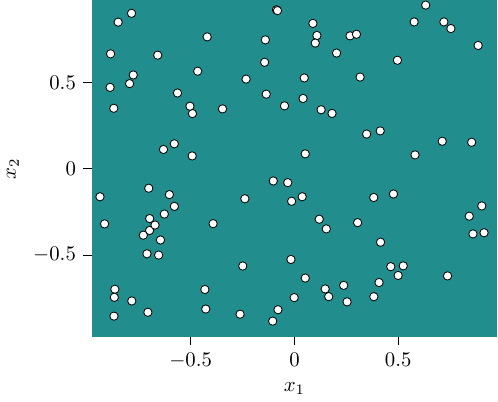} &
		\frameimg{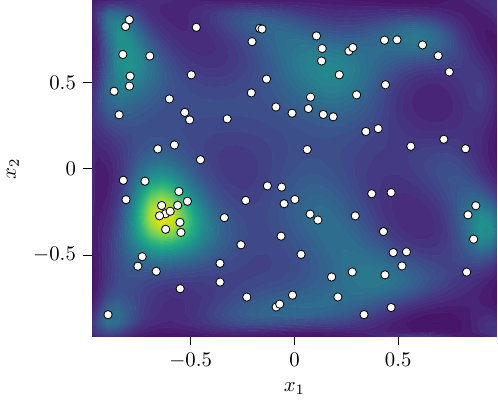} &
		\frameimg{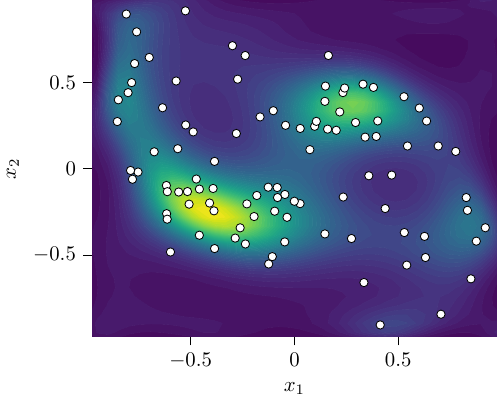} &
		\frameimg{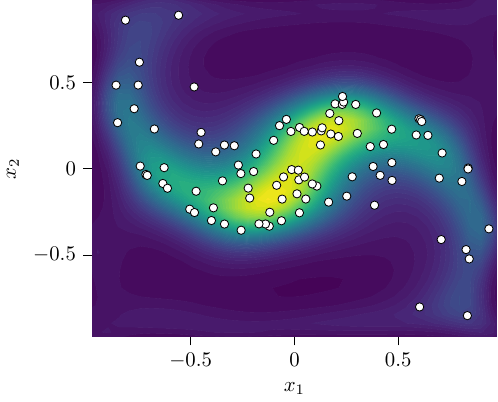} \\[4pt]
		\rowlabel{(b) \aalgo/} &
		\frameimg{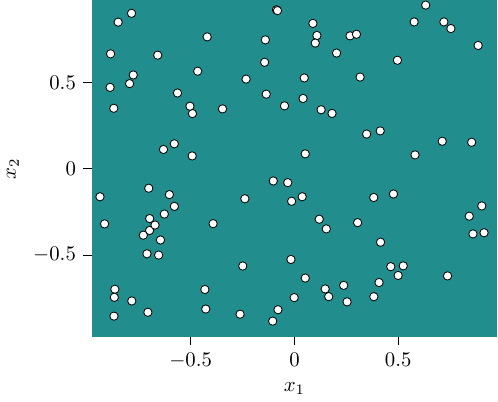} &
		\frameimg{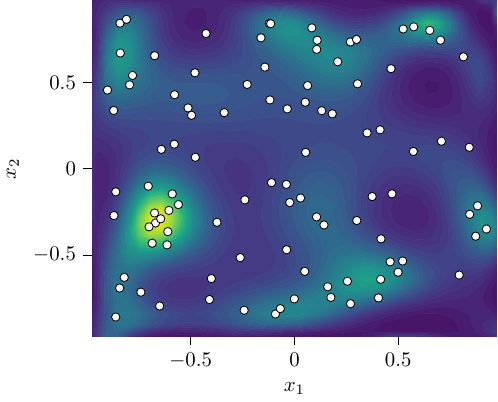} &
		\frameimg{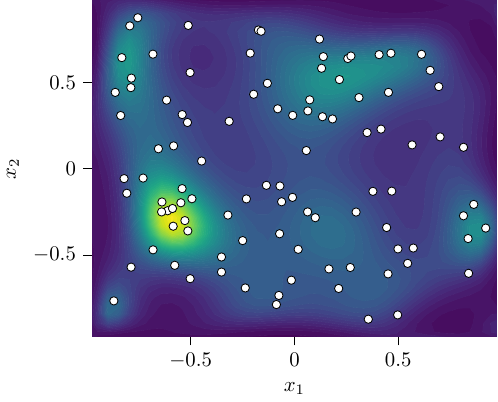} &
		\frameimg{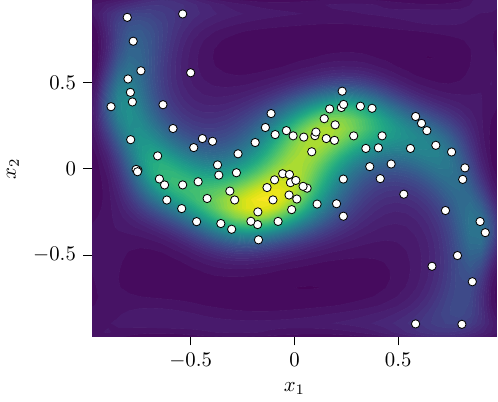} \\
      & \small $\iter = 0$ & \small $\iter = 2500$ & \small $\iter = 10000$ & \small $\iter = 140000$ 
	\end{tabular}
	\caption{Evolution of the agents' states (white dots) at different iterations $\iter$ (columns) of (a) \algo/ (top row) and (b) \aalgo/ (bottom row), with the learned density $\p(\cdot, \yit)$ in the background.}
	\label{fig:TAC:frames}
	\label{fig:TAC:frames_BILD}\label{fig:TAC:frames_REBILD}%
\end{figure*}

In particular, these quantities converge to 0 implying the convergence of the sequences $\{\xt\}_{\iter\in\N}$ and $\{\yt\}_{\iter\in\N}$ generated by both algorithms to a stationary point of Problem~\eqref{eq:bilevel_problem}. 
Then, in Fig.~\ref{fig:TAC:frames}, we provide snapshots of the robots' configuration during the execution of \algo/ and \aalgo/, showing how the swarm organizes itself and learns its macroscopic density to mimic the desired $\pstar$.
In particular, the top row of Fig.~\ref{fig:TAC:frames} reports the evolution of the agents' states (white dots) at different iterations $\iter$ of \algo/, while the bottom row shows the same evolution for \aalgo/, in both cases with the learned density $\p(\cdot, \yit)$ in the background.
It is possible to observe how the agents' states and the learned $\p(\cdot, \yit)$ evolve in order to mimic the desired $\pstar$.

\section{Conclusions}

In this paper, we proposed two distributed algorithms to optimize the macroscopic behavior of a multi-agent system.
We introduced a bilevel optimization formulation and design \algo/ by combining a distributed consensus strategy to learn the current macroscopic description, with a distributed hypergradient update on the microscopic state to improve the overall macroscopic behavior.
Then, we developed \aalgo/, a Hessian-free and communication-efficient version of \algo/, by introducing an auxiliary variable dedicated to estimating the descent direction of the upper-level problem.
This variable is updated through a consensus-based strategy that avoids the need to exchange local Hessian information among the agents, thereby reducing the number of exchanged quantities compared to \algo/.
We proved the convergence of both algorithms to stationary points of the problem and validated the proposed approach through numerical simulations.
\appendix
\subsection{Semi-global LaSalle's Principle for Two-Timescale Systems}
\label{sec:SP}
\setcounter{theorem}{0}
\renewcommand{\thetheorem}{\thesubsection.\arabic{theorem}}
\renewcommand{\theHtheorem}{appendix.\thesubsection.\arabic{theorem}}%

In this section, we report a result for two-timescale systems that is used in the proof of Theorem~\ref{thm:convergence} and Theorem~\ref{thm:convergence_eff}.
It extends~\cite[Theorem~3]{carnevale2025unifying} to a semi-global setting, where the Lipschitz continuity assumptions do not hold globally.
\begin{theorem}
   \label{thm:semi_global_lasalle}
   Consider the two-timescale system
   \begin{subequations}
      \label{eq:two_timescale_system}
      \begin{align}
         \sstp &= \sst + \dd \fslow(\sst, \sft) \label{eq:slow_timescale_system} 
         \\
         \sftp &= \ffast(\sst, \sft), \label{eq:fast_timescale_system}
      \end{align}
   \end{subequations}
   where $\dd>0$, while $\fslow : \R^{\dims} \times \R^{\dimf} \to \R^{\dims}$ and $\ffast : \R^{\dims} \times \R^{\dimf} \to \R^{\dimf}$ are locally Lipschitz continuous functions.
   Assume that there exist forward invariant sets $\cSs \subset \R^{\dims}$ and $\cSf \subset \R^{\dimf}$ for Subsystem~\eqref{eq:slow_timescale_system} and Subsystem~\eqref{eq:fast_timescale_system}, respectively.
   Further assume that there exists a locally Lipschitz continuous function $\heq : \cSs \to \cSf$ such that $\heq(\sS) = \ffast(\sS, \heq(\sS))$ for all $\sS \in \cSs$.
   Let the boundary layer system associated to~\eqref{eq:two_timescale_system} be defined as
   \begin{align*}
      \tsftp = \ffast(\sS, \tsft + \heq(\sS)) - \heq(\sS),
      \end{align*}
   for an arbitrary $\sS \in \cSs$ and $\tsft \coloneq \sft - \heq(\sS)$.
   On the other hand, let the reduced system be defined as
   \begin{align*}
      \sstp = \sst + \dd \fslow(\sst, \heq(\sst)).
   \end{align*}
   Assume that for all $\sS \in \cSs$ and $\tsf + \heq(\sS) \in \cSf$, there exist $\LyapB: \R^{\dimf} \to \R$ and $b_1, b_2, b_3, b_4 > 0$ such that
   \begin{subequations}
      \label{eq:lyapunov_boundary_layer_appendix}
      \begin{align}
         &b_1 \|\tsf\|^2 \leq \LyapB(\tsf) \leq b_2 \|\tsf\|^2 
         \label{eq:lyapunov_boundary_layer_1_appendix}
         \\
         &\LyapB(\ffast(\sS, \tsf + \heq(\sS)) - \heq(\sS)) - \LyapB(\tsf) \leq -b_3 \|\tsf\|^2 
         \\
         &\lvert\LyapB(\tsf) - \LyapB(\tsf')\rvert \leq b_4 \|\tsf - \tsf'\|\left(\|\tsf\| + \|\tsf'\|\right). 
      \end{align}
   \end{subequations}
   Further, assume that for all $\sS \in \cSs$ there exist a radially unbounded $\LyapR: \cSs \to \R$ and $\bdo, c_1, c_2, c_3, c_4 > 0$ such that for all $\bd \in (0, \bdo)$ it holds
      \begin{align*}
         &\LyapR(\sS + \dd \fslow(\sS, \heq(\sS))) - \LyapR(\sS) \leq - \dd c_1 \D(\sS)^2 
         \\
         &\norm{\nabla \LyapR(\sS)} \leq c_2 \D(\sS) 
         \\
         &\norm{\nabla \LyapR(\sS) - \nabla \LyapR(\sS')} \leq c_3 \norm{\sS - \sS'}
         \\
         &\norm{\fslow(\sS, \heq(\sS))} \leq c_4 \D(\sS). 
      \end{align*}
   Then, for all $(\sS^0, \sF^0) \in \cSs \times \cSf$ and $\iter \in \N$, there exists $\bd \in (0, \bdo)$ such that for any $\dd \in (0, \bd)$, there exists $\psii(\dd) > 0$, such that the trajectories of~\eqref{eq:two_timescale_system} satisfy
   \begin{align}
      \label{eq:bound_delta_V_appendix}
      \LyapTot(\sstp&, \sftp - \heq(\sstp)) - \LyapTot(\sst, \sft - \heq(\sst)) 
      \notag\\
      &\leq -\psii(\dd) \left(\D(\sst)^2 + \|\sft - \heq(\sst)\|^2\right), 
   \end{align}
   where $\LyapTot : \cSs \times \cSf \to \R$ is defined as
   \begin{align}
      \LyapTot(\sS, \tsf) \coloneq \LyapR(\sS) + \LyapB(\tsf).
   \end{align}
\end{theorem}
\begin{proof}
   Let $\compvt \coloneq \{(\sst, \sft) \in \cSs \times \cSf : \LyapTot(\sst, \sft - \heq(\sst)) \leq \vlt\}$, for some $\vlt \in \R$ and $\iter \in \N$.
   We note that $\compvt$ is a compact set because $\LyapR$ is radially unbounded and $\LyapB$ satisfies~\eqref{eq:lyapunov_boundary_layer_1_appendix}.
   Then, since the functions $\fslow(\sS, \sF)$ and $\ffast(\sS, \sF)$ are continuous, the image of $\compvt$ through the map $(\sst,\sft) \mapsto (\sstp,\sftp)$ is also a compact set. 
   Therefore, for all $(\sst,\sft) \in \compvt$ and $\dd \in [0,\bar{\dd}_1]$, it is always possible to find a $\bvlt \in \R$ and a corresponding compact set $\compbvt \coloneq \{(\sS, \sF) \in \cSs \times \cSf : \LyapTot(\sS, \sF - \heq(\sS)) \leq \bvlt\}$ such that both $(\sst,\sft) \in \compbvt$ and $(\sstp,\sftp) \in \compbvt$.
   Then, the compactness of $\compbvt$ and the Lipschitz properties of $\fslow(\sS, \sF)$, $\ffast(\sS, \sF)$, and $\heq(\sS)$ imply that these functions are Lipschitz continuous for all $(\sS, \sF) \in \compbvt$.
   At this point, for all $(\sst, \sft) \in \compbvt$ and $\iter \in \N$, we can proceed exactly as in the proof of~\cite[Theorem~3]{carnevale2025unifying} to show that there exists $\bdo > 0$ such that for any $\dd \in (0, \bdo)$, there exists $\psii(\dd) > 0$, such that the trajectories of~\eqref{eq:two_timescale_system} satisfy Equation~\eqref{eq:bound_delta_V_appendix}.
   Note that the Lipschitz continuity of $\fslow(\sS, \sF)$, $\ffast(\sS, \sF)$, and $\heq(\sS)$ is guaranteed only locally over the set $\compbvt$ and thus the parameters $\bdo$ and $\psii(\dd)$ should be functions of $\iter$.
   However, we point out that for any initial condition $(\sS^0, \sF^0) \in \cSs \times \cSf$, there exist $\bvlinit \in \R$ and a compact set $\compbvinit \coloneq \{(\sS, \sF) \in \cSs \times \cSf : \LyapTot(\sS, \sF - \heq(\sS)) \leq \bvlinit\}$ which is forward invariant for the system~\eqref{eq:two_timescale_system}.
   In particular, the forward invariance of $\compbvinit$ is guaranteed by Equation~\eqref{eq:bound_delta_V_appendix}, since it ensures that $\LyapTot(\sst, \sft - \heq(\sst))$ is non-increasing along the system trajectories.
   Consequently, the Lipschitz continuity of $\fslow(\sS, \sF)$, $\ffast(\sS, \sF)$, and $\heq(\sS)$ remains valid along the system trajectories for all $\iter \in \N$ and their Lipschitz constants depend only on the initial conditions $(\sS^0, \sF^0) \in \compbvinit$.
   Then for all $(\sS^0, \sF^0) \in \cSs \times \cSf$, the parameters $\bdo$ and $\psii(\dd)$ can be found independently of $\iter$.
   This concludes the proof.
\end{proof}

\subsection{Proof of Proposition~\ref{prop:proj_gradient_descent}}
\label{app:proof_prop_proj_gradient_descent}
First, we note that the Lipschitz continuity of $\nabla \ell(\x)$, implies the $\Lipf$-weak convexity of $\ell(\x)$, for all $\x \in \cC$.
Then, for all $\stepx \!\in\! (0, \bstepxt)$ with $\bstepxt \!\coloneq\! \frac{1}{\Lipf}$, $\LyapS(\x)$ has Lipschitz continuous gradient, with Lipschitz constant $\Lipmor(\stepx) \coloneq \max(\frac{1}{\stepx} , \frac{\Lipell}{1 - \stepx \Lipell}) > 0$ (see~\cite[Lemma 3.1]{bohm2021variable}).
In detail, it holds
\begin{align}\label{eq:nabla_Lyap}
   \nabla \LyapS(\x) = \frac{1}{\stepx} \left(\x - \hx(\x)\right).
\end{align}
To lighten the notation, in the following we drop the dependence of $\hx(\x)$ and $\bax(\x)$ on $\x$.
We proceed by studying the increment of $\LyapS$ along the trajectories of system~\eqref{eq:reduced} to verify~\eqref{eq:lyapunov_reduced_decrease}, namely
\begin{align}
   \!\!\!\Delta \LyapS\!\left(\x\right) &\!\coloneq \LyapS\left(\x + \conv (\bax - \x)\right) - \LyapS\left(\x\right)
   \notag\\
   \!\!\!&\stackrel{(a)}{\leq} \!- \frac{\conv}{\stepx} \left(\x - \hx\right)\T \!\! \left(\x - \bax\right) \!+\! \frac{\Lipmor(\stepx) \conv^2}{2} \norm{\x - \bax}^2\!\!, \label{eq:delta_W}
\end{align}
where in $(a)$ we use the Descent Lemma~\cite[Proposition 6.1.2]{bertsekas2015convex} and the definition of $\hx$.
By the law of cosines, we note that
\begin{align}\label{eq:x_hx_minus_x_tx}
   2\left(\x \!-\! \hx\right)\T\!\left(\x \!-\! \bax\right) &= \norm{\x \!-\! \hx}^2 \!+\! \norm{\x \!-\! \bax}^2 \!-\! \norm{\bax \!-\! \hx}^2.
\end{align}
Now, by definition of $\bax$ and $\hx$ and denoting with $\Nc{\cC}[\cdot]$ the normal cone operator of the set $\cC$, we note that
\begin{align*}
   \frac{\left(\x \!-\! \bax\right)}{\stepx} \!-\! \nabla \ell(\x) \!\in\! \Nc{\cC}[\bax]
   \quad \text{and} \quad
   \frac{\left(\x \!-\! \hx\right)}{\stepx} \!-\! \nabla \ell(\hx) \!\in\! \Nc{\cC}[\hx]. 
\end{align*}   
Since the set $\cC$ is closed and convex by assumption,
the operator $\Nc{\cC}[\cdot]$ is monotone and, thus, it holds
\begin{align*}
   \left(\frac{\left(\x - \bax\right)}{\stepx}  - \nabla \ell(\x) - \frac{\left(\x - \hx\right)}{\stepx} + \nabla \ell(\hx)\right)\T (\bax - \hx) \geq 0.
\end{align*}   
Then, by rearranging the terms in the above inequality and by leveraging the Lipschitz continuity of $\nabla \ell(\x)$ we get
\begin{align*}
   -\norm{\bax - \hx}^2 
   \geq -\stepx\Lipell\norm{\bax - \hx}\norm{\x - \hx}.
\end{align*}
Without loss of generality, let $\bax \neq \hx$. 
We conclude that 
\begin{align}\label{eq:bound_tx_th_proof}
   \norm{\bax - \hx} \leq \stepx\Lipell \norm{\x - \hx}.
\end{align}
which proves property $(ii)$.
Further, we can bound the term $\norm{\x - \bax}$ in~\eqref{eq:x_hx_minus_x_tx} as
\begin{align}
	\label{eq:bound_x_bx}
   \norm{\x - \bax} &\leq \norm{\x - \hx} + \norm{\hx - \bax} 
   \notag\\
	&\stackrel{(a)}{\leq} \norm{\x - \hx} + \stepx\Lipell \norm{\x - \hx}
   \notag\\
   &= (1 + \stepx\Lipell)\norm{\x - \hx},
\end{align}
where in $(a)$ we used~\eqref{eq:bound_tx_th}.
By plugging~\eqref{eq:bound_tx_th} and~\eqref{eq:bound_x_bx} into~\eqref{eq:x_hx_minus_x_tx} we get
\begin{align}
   2\left(\x - \hx\right)\T\left(\x - \bax\right) &\stackrel{(a)}{\geq} \norm{\x - \hx}^2 + \norm{\x - \bax}^2 - \stepx^2 \Lipell^2 \norm{\x - \hx}^2
   \notag\\   
   &\stackrel{(b)}{\geq} \frac{1 - \stepx^2 \Lipell^2}{(1 + \stepx \Lipell)^2}\norm{\x - \bax}^2 + \norm{\x - \bax}^2 
   \notag\\
   &= \left(1 +  \frac{1 - \stepx^2 \Lipell^2}{(1 + \stepx \Lipell)^2}\right)\norm{\x - \bax}^2
   \notag\\
   &= \frac{2}{1 + \stepx\Lipell} \norm{\x - \bax}^2,
   \label{bound_x_hx_x_tx}
\end{align}
where in $(a)$ we used~\eqref{eq:bound_tx_th}, while in $(b)$ we used~\eqref{eq:bound_x_bx} and rearranged the terms.
Now, we plug~\eqref{bound_x_hx_x_tx} into~\eqref{eq:delta_W} and use the fact that $\conv \in [0, 1]$ to get
\begin{align*}
   \Delta \LyapS\left(\x\right) \leq - \conv \left(\frac{1}{\stepx \left(1 + \stepx \Lipell\right)} - \frac{\Lipmor(\stepx)}{2}\right) \norm{\x - \bax}^2.
\end{align*}
At this point, we need to show that there exists $\bstepx > 0$ such that, for all $\stepx \in (0, \bstepx]$, it holds
\begin{align}\label{eq:app_moreau:coeff_condition}
   \frac{1}{\stepx \left(1 + \stepx \Lipell\right)} - \frac{\Lipmor(\stepx)}{2} > 0.
\end{align}
As we already mentioned, $\Lipmor(\stepx) = \max\left(\frac{1}{\stepx}, \frac{\Lipell}{1 - \stepx\Lipell}\right)$ depends on $\stepx$.
In particular, we note that
\begin{align*}
   \frac{\Lipell}{1 - \stepx \Lipell} \leq \frac{1}{\stepx} 
   \iff \stepx\Lipell \leq 1 - \stepx \Lipell
   \iff  \stepx \leq \frac{1}{2 \Lipell}.
\end{align*}
Let us consider $\bstepx \coloneq \frac{1}{2\Lipell} < \bstepxt$. 
With this choice, we have $\Lipmor(\stepx) = \frac{1}{\stepx}$ for $\stepx \in (0, \bstepx]$, thus proving property $(i)$ together with the definition of $\nabla \LyapS(\x)$ (cf.~\eqref{eq:nabla_Lyap}).
Additionally, we can rewrite~\eqref{eq:app_moreau:coeff_condition} as 
\begin{align*}
   \frac{1}{\stepx \left(1 + \stepx \Lipell\right)} - \frac{\Lipmor(\stepx)}{2}
   &= \frac{1}{\stepx \left(1 + \stepx \Lipell\right)} - \frac{1}{2\stepx}
   \\
   &= \frac{1}{\stepx}\,\frac{1 - \stepx \Lipell}{2\left(1 + \stepx \Lipell\right)},
\end{align*}
which is positive for all $\stepx \in (0, \bstepx]$, since $\bstepx \leq \bstepxt = \frac{1}{\Lipell}$.
Finally, we prove property $(iii)$ of the theorem by setting $c_1 > 0 $ considering the worst-case scenario, i.e., $\stepx = \bstepx$, which yields $c_1 \coloneq \frac{1}{\bstepx}\,\frac{1 - \bstepx \Lipell}{2\left(1 + \bstepx \Lipell\right)} = \frac{\Lipell}{3}$.

\subsection{Proof of Lemma~\ref{lem:GT_semiglobally_exp_stable}} \label{sec:proof_GT_semiglobally_exp_stable}
System~\eqref{eq:GT} is a reformulation of the gradient tracking algorithm expressed in suitable coordinates with an arbitrarily fixed $x \in \cCi^N$.
We analyze it with the same Lyapunov function used in~\cite{notarnicola2023gradient} for a single-problem context, namely 
   \begin{align*}
      \LyapF_1(\tstateF_1,\tstateF_2) \coloneq 
      \begin{bmatrix}
         \tstateF_1\\
         \tstateF_2
      \end{bmatrix}\T P_{\tny{GT}}\begin{bmatrix}
         \tstateF_1\\
         \tstateF_2
      \end{bmatrix},
   \end{align*}
   where $P_{\tny{GT}} = P_{\tny{GT}}\T \in \R^{(2N-1)\dimth \times (2N-1)\dimth}$ is a positive definite matrix, see~\cite{notarnicola2023gradient} for its specific definition. 
   Since $\LyapF_1$ is a quadratic form with $P_{\tny{GT}} = P_{\tny{GT}}\T > 0$, the bounds~\eqref{eq:GT_bounds} and~\eqref{eq:GT_lip} are trivially satisfied.
   For any $\uu > 0$ and $\x \in \cCi^N$, 
   let us introduce the compact set $\Syu$ defined as
   \begin{align*}
      \Syu \coloneq \{&(\stateF_1,\stateF_2) \in \R^{(2N-1)\dimth} \mid
      \notag\\
       &\LyapF_1(\stateF_1 - \1\thh(x),\stateF_2 + \Rmat\T \Gggrad(\x,\1\thh(x))) \leq \uu \}.
   \end{align*} 
   By Assumption~\ref{ass:lower_cost}, for all $\uu > 0$ and $(\x,\stateF) \in \cCi^N \times \Syu \times \R^{(N-1)\dimth\times\dimth}$, we can ensure that $\g(x,\stateF_1)$ is $\reg$-strongly convex in $\stateF_1$ with $\Lipg$-Lipschitz continuous gradients.
   By recalling that $\cG$ is strongly connected and $\cA$ is doubly stochastic (cf.~Assumption~\ref{ass:graph}), we slightly adapt ~\cite[Theorem~4.3]{notarnicola2023gradient} to show that, for all $\uu>0$ and $(\stateF_1, \stateF_2) \in \Syu$, there exists $\bar{\step}_y > 0$ such that, for all $\stepy \in (0,\bar{\step}_y)$, we can bound the increment $\Delta \LyapF_1(\tstateF_1,\tstateF_2) \coloneq \LyapF_1(\fgt(\x,\tstateF_1,\tstateF_2)) - \LyapF_1(\tstateF_1,\tstateF_2)$ of $\LyapF_1$ along the trajectories of system~\eqref{eq:GT} as 
   \begin{align}
      \Delta \LyapF_1(\tstateF_1,\tstateF_2) \leq - \bconst\norm{\begin{bmatrix}\tstateF_1\\\tstateF_2\end{bmatrix}}^2,
      \label{eq:increment_lyapF_1}
   \end{align}
   for some $\bconst > 0$.
   We point out that~\cite[Theorem~4.3]{notarnicola2023gradient} would require global Lipschitz continuity properties,
   but in our case, $\nabla_2 \g(\x,\stateF_1)$ is Lipschitz continuous only for all $(\stateF_1,\stateF_2) \in \Syu$.
   However, we note that for all initial conditions $\stateF_1^0, \stateF_2^0 \in \R^{(2N-1)\dimth}$ there exists $\uu_0 > 0$ such that $\stateF_1^0, \stateF_2^0 \in \Syuinit$.
   Further, the inequality~\eqref{eq:increment_lyapF_1} ensures that the set $\Syuinit$ remains invariant for Subsystem~\eqref{eq:GT}, which justifies the Lipschitz continuity of $\nabla_2 \g(\x,\stateF_1)$ along the trajectories of Subsystem~\eqref{eq:GT}.
   Hence, by induction, the origin of Subsystem~\eqref{eq:GT} is semiglobally exponentially stable.

\subsection{Proof of Lemma~\ref{lem:lyapunov_boundary_layer}}\label{sec:proof_lyapunov_boundary_layer}
   We start by applying Lemma~\ref{lem:GT_semiglobally_exp_stable} to Subsystem~\eqref{eq:GT}.
   Therefore, there exists $\LyapF_1: \R^{N\dimth} \times \R^{(N-1)\dimth} \to \R_{\geq 0}$ such that for all $\tstateF_1 \in \R^{N\dimth}$ and $\tstateF_2 \in \R^{(N-1)\dimth}$, there exists $\bstepy > 0$ such that for all $\stepy \in (0, \bstepy)$, Inequality~\eqref{eq:semiglogal_GT_inequality} holds for some $\bconst > 0$.
   Then, we study subsystem~\eqref{eq:dynamic_consensus} by introducing $\LyapF_2: \R^{(N-1)\dimth\times\dimth} \to \R$
   \begin{align}
      \LyapF_2(\tstateF_3) \coloneq \tr(\tstateF_3\T P\tstateF_3),
   \end{align}

   where $P = P\T \in \R^{(N-1)\dimth \times (N-1)\dimth}$ is the solution to
   \begin{align}\label{eq:lyapunov_eq}
      (\Rmat\T A\Rmat)\T P \Rmat\T A\Rmat - P = -I.
   \end{align}
  In light of Assumption~\ref{ass:graph}, the matrix $\Rmat\T A\Rmat$ is Schur (cf.~\cite[Theorem~4.3]{notarnicola2023gradient}), and thus $P$ is unique and positive definite.
   Then, since $\drift(\x,\tstateF_1)$ is continuously differentiable (cf. Assumption~\ref{ass:lower_cost}), it is also $\Lip_{\drift}$-Lipschitz continuous, for some $\Lip_{\drift} > 0$ in the compact set containing the trajectories of $\tstateF_1$ uniformly in $\x \in \cCi^N$.
   Therefore, increment $\Delta \LyapF_2(\tstateF_3) \coloneq \LyapF_2(\Rmat\T A \Rmat \tstateF_3 + \drift(\x,\tstateF_1)) - \LyapF_2(\tstateF_3)$ of $\LyapF_2$ along the trajectories of system~\eqref{eq:dynamic_consensus} reads as 
   \begin{align}
      \Delta \LyapF_2(\tstateF_3) 
      &= \tr\left(\tstateF_3\T (\Rmat\T A\Rmat)\T P (\Rmat\T A\Rmat) \tstateF_3\right) - \tr\left(\tstateF_3\T P \tstateF_3\right) 
      \notag\\ 
      &\hspace{13pt}
      + \tr\left(2 \tstateF_3\T (\Rmat\T A\Rmat)\T P \drift(\x,\tstateF_1)\right) 
      \notag\\ 
      &\hspace{13pt}
      + \tr\left(\drift(\x,\tstateF_1)\T P \drift(\x,\tstateF_1)\right)
      \notag\\
      &\stackrel{(a)}{\leq} -\|\tstateF_3\|^2_{F} + 2 \|\tstateF_3\|_{F} \|\Rmat\T A\T\Rmat P \|_{F} \norm{\drift(\x,\tstateF_1)}_{F} 
      \notag\\
      &\hspace{13pt}
      + \norm{P}_{F}\norm{\drift(\x,\tstateF_1)}_{F}^2
      \notag\\
      &\stackrel{(b)}{\leq} -\|\tstateF_3\|^2_{F}
      + 2 \Lip_{\drift}\|\tstateF_3\|_{F} \|\Rmat\T A\T \Rmat P \|_{F} \norm{\tstateF_1 }
      \notag\\ 
      &\hspace{13pt}
      + \Lip_{\drift}^2\norm{P}_{F}\norm{\tstateF_1}^2
      \notag\\
      &\stackrel{(c)}{\leq} -\|\tstateF_3\|^2_{F}
      + 2 \Lip_{\drift}\|\tstateF_3\|_{F} \| \Rmat\T A\T \Rmat P \|_{F} \norm{\begin{bmatrix}\tstateF_1 \\ \tstateF_2\end{bmatrix}}
      \notag\\ 
      &\hspace{13pt}
      + \Lip_{\drift}^2\norm{P}_{F}\norm{\begin{bmatrix}\tstateF_1 \\ \tstateF_2\end{bmatrix}}^2,
      \label{eq:increment_lyapF_2}
   \end{align}
   where in $(a)$ we apply~\eqref{eq:lyapunov_eq} with the linearity of the trace, the property $\tr(X\T Y) \leq \|X\|_F \|Y\|_F$ for two matrices $X$ and $Y$, and the sub-multiplicative property of the Frobenius norm.
   In $(b)$ we use the Lipschitz continuity of $\drift(\x,\tstateF_1)$, and the fact that $\drift(\x,0) = 0$, while in $(c)$ we use $\|\tstateF_1\| \leq \|\col(\tstateF_1 , \tstateF_2)\|$.
   With these results at hand, we now introduce the Lyapunov function $\LyapF: \R^{(2N-1)\dimth} \times \R^{(N-1)\dimth \times \dimth} \to \R$
   \begin{align}
      \LyapF(\tstateF_1,\tstateF_2,\tstateF_3) \coloneq \LyapF_1(\tstateF_1,\tstateF_2) + \pr \LyapF_2(\tstateF_3),
   \end{align}
   where $\pr > 0$ is a design parameter to be selected.
   By~\eqref{eq:GT_bounds} and~\eqref{eq:GT_lip}, and since $\LyapF_2$ is a quadratic form with $P = P\T > 0$, the bounds~\eqref{eq:lyapunov_boundary_layer_1} and~\eqref{eq:lyapunov_boundary_layer_3} hold.
   To verify~\eqref{eq:lyapunov_boundary_layer_2}, let us introduce $t_1 \coloneq \Lip_{\drift}^2 \norm{P}_{F}$ and $t_2 \coloneq 2 \Lip_{\drift}\norm{\Rmat\T \adjKron\T \Rmat P}_{F}$. 
   By using~\eqref{eq:semiglogal_GT_inequality} and~\eqref{eq:increment_lyapF_2}, the increment of $\Delta \LyapF(\tstateF_1,\tstateF_2,\tstateF_3) \coloneq \Delta \LyapF_1(\tstateF_1,\tstateF_2) + \pr \Delta \LyapF_2(\tstateF_3)$ along the trajectories of system~\eqref{eq:err_boundary_layer} satisfies
   \begin{align*}
      \Delta \LyapF(\tstateF_1,\tstateF_2,\tstateF_3) \!\leq\! 
      - \!\! \begin{bmatrix}
         \norm{\begin{bmatrix}
         \tstateF_1\\\tstateF_2
         \end{bmatrix}}
         \\
         \|\tstateF_3\|_{F}
      \end{bmatrix}\T  
      \!\!\!\underbrace{\begin{bmatrix}
         \bconst \!-\! \alpha t_1& -\alpha t_2
         \\
         -\alpha t_2 &\alpha
      \end{bmatrix}}_{Q(\alpha)}
      \!\!\begin{bmatrix}
         \norm{\begin{bmatrix}
         \tstateF_1\\\tstateF_2
         \end{bmatrix}}
         \\
         \|\tstateF_3\|_{F}
      \end{bmatrix}\!\!,
   \end{align*}
   for all $\tstateF \in \R^{(2N-1)\dimth} \times \R^{(N-1)\dimth \times \dimth}$ such that $(\tstateF_1 + \1\thh(x), \tstateF_2 - \Rmat\T \!\Gggrad(\x,\1\thh(x))) \in \Syu$. 
   By selecting $\pr \in (0,\bar{\pr})$ with $\bar{\pr} \coloneq \frac{\bconst}{t_1 + t_2^2}$,
   Sylvester's criterion ensures the positive definiteness of $Q(\alpha)$, since $\bconst - \pr t_1 > 0$ and $\det Q(\pr) = \pr\left(\bconst - \pr (t_1 + t_2^2)\right) > 0$. 
   Thus, also~\eqref{eq:lyapunov_boundary_layer_2} is achieved.

\subsection{Proof of Lemma~\ref{lem:lyapunov_reduced}}\label{sec:proof_lyapunov_reduced}
   We start by showing that $\nabla \ell(\x) \coloneq \nabla \thh(\x) \nabla \f(y)\!\!\mid_{y=\thh(\x)}$ is Lipschitz continuous for all $\x \in \cCi^N$.
   In light of the compactness of $\cCi^N$ (cf.~Assumption~\ref{ass:upper_cost}), the continuous differentiability property of $\nabla_{1,2}^2 \g(\x, \thh(\x))$ (cf.~Assumption~\ref{ass:lower_cost}) implies the boundedness and Lipschitz continuity of $\nabla_{1,2}^2 \g(\x, \thh(\x))$ for all $\x \in \cCi^N$.  
   Hence, the Lipschitz continuity of $\thh(\x)$ follows by~\cite[Lemma 2.2]{ghadimi2018approximation}.
   Then, for all $\x \in \cCi^N$, the Lipschitz continuity and boundedness of $\Hess(\thh(\x))$ follow since it is obtained from the composition of continuously differentiable functions.
   Similarly, it can be shown that $\nabla f(\y)\!\!\mid_{y=\thh(\x)}$ is Lipschitz continuous and bounded.
   Thus, the $\Lipf$-Lipschitz continuity of $\nabla \ell(\x)$ follows since $\nabla \ell(\x)$ is the product of Lipschitz continuous and bounded functions. 
   Let $\LyapS(\x) \coloneq \inf_{\y \in \cCi^N} (\ell(\y) + \frac{1}{2\stepx} \!\norm{\y - \x}^2)$ be the Moreau envelope of $\ell(\x)$. 
   By applying Proposition~\ref{prop:proj_gradient_descent} with $\cC = \cCi^N$,
   there exists $\bstepx >0$ such that for all $\stepx \in (0, \bstepx)$ and $\conv \in (0, 1)$, $\nabla \LyapS(\x)$ is Lipschitz continuous with constant $\Lipmor(\stepx) = \frac{1}{\stepx}$. 
   It reads as
	\begin{align*} 
		\nabla \LyapS(\x) = \frac{1}{\stepx} \left(\x - \hx(\x)\right),
	\end{align*}
   where $\hx(\x) \coloneq {\argmin_{\y \in \cCi^N}} \left(\ell(\y) + \frac{1}{2\stepx} \norm{\y - \x}^2\right)$.
   To lighten the notation, in the following we drop the dependence of $\hx(\x)$ and $\bax(\x)$ on $\x$.
   Further, the increment of $\LyapS$ along the trajectories of system~\eqref{eq:reduced} is bounded by Equation~\eqref{eq:app_moreau:Lyap_decrease} for all $\stepx \in (0, \bstepx)$ and $\conv \in (0, 1)$.
   Namely,
   \begin{align*}
      \LyapS\left(\x + \conv (\bax - \x)\right) - \LyapS\left(\x\right) \leq - \conv c_1 \norm{\x - \bax}^2,
   \end{align*}
   for all $\x \in \cCi^N$ and $c_1 = \frac{\Lipell}{3}$.
   Then, Inequality~\eqref{eq:lyapunov_reduced_decrease} is achieved. %

   Now, we proceed by verifying~\eqref{eq:lyapunov_reduced_nabla_bound}.
   We note that
   \begin{align*}
      \norm{\x - \hx} 
      &\!\stackrel{(a)}{\leq}\! \norm{\x - \bax} + \norm{\bax - \hx}
      \!\stackrel{(b)}{\leq}\! \norm{\x - \bax} + \stepx \Lipf \norm{\x - \hx}\!,
   \end{align*}
   where in $(a)$ we add and subtract $\bax$ and apply the triangle inequality, while in $(b)$ we used Equation~\eqref{eq:bound_tx_th}.
   It follows that
   \begin{align*}
       \norm{\x - \hx} \leq \frac{1}{1 - \stepx \Lipf} \norm{\x - \bax}.
   \end{align*}
   Hence, we verify~\eqref{eq:lyapunov_reduced_nabla_bound} with $\cc \coloneq \frac{1}{\stepx(1 - \stepx \Lipf)}$. 
   Finally,~\eqref{eq:lyapunov_reduced_lip} holds by Lipschitz continuity of $\nabla \LyapS(\x)$.

\subsection{Proof of Lemma~\ref{lem:lyapunov_boundary_layer_eff}} \label{sec:proof_lyapunov_boundary_layer_eff}
   As for System~\eqref{eq:err_boundary_layer}, the System~\eqref{eq:boundary_layer_eff} is a cascade of two subsystems.
   In detail, it consists in a cascade of two different reformulations of a gradient tracking algorithm with an arbitrarily fixed $x \in \cCi^N$.
   To highlight this structure, we rewrite System~\eqref{eq:boundary_layer_eff} as
   \begin{subequations}\label{eq:cascade_system_eff}
      \begin{align}
         \begin{bmatrix}
            \tseffFtp_1 
            \\
            \tseffFtp_3
         \end{bmatrix} &\!=\! \fgt(\x, \tseffFt_1,\tseffFt_3)
         \label{eq:GT_eff}
         \\
         \begin{bmatrix}
            \tseffFtp_2
            \\
            \tseffFtp_4 
         \end{bmatrix} &\!=\! \begin{bmatrix}
         \adjKron \tseffFt_2 \!- \stepv \left(\Rmat\tseffFt_4 \!+\! \Gv(\x,\tseffFt_1 \!+\! \1\thh(\x), \tseffFt_2 \!+\! \1\vstar(\x))\right)  
         \\
         \Rmat\T \adjKron\Rmat \tseffFt_4 \!+\! M\! \left(\Gv(\x,\tseffFt_1 \!+\! \1\thh(\x),\tseffFt_2 \!+\! \1\vstar(\x))
         \right)
      \end{bmatrix}
      \notag\\
      &\hspace{10pt} +
      \begin{bmatrix}
         \stepv\Gv(\x,\1\thh(\x), \1\vstar(\x))
         \\
         - M \Gv(\x,\1\thh(\x), \1\vstar(\x))
      \end{bmatrix}.
         \label{eq:aux_upd}
      \end{align}
   \end{subequations}
   Note that Subsystem~\eqref{eq:GT_eff} corresponds to Subsystem~\eqref{eq:GT} and, thus, by Lemma~\ref{lem:GT_semiglobally_exp_stable} for all $\seffFt_1\in\R^{N\dimth}$ and $\tseffFt_3\in\R^{(N-1)\dimth}$ there exist $\LyapF_1 : \R^{(2N-1)\dimth} \to \R$ and $\bstepy > 0$ such that, for all $\stepv \in (0,\bstepv)$, 
   the increment $\Delta \LyapF_1(\tseffFt_1,\tseffFt_3) \coloneq \LyapF_1(\fgt(\x, \tseffFt_1,\tseffFt_3)) - \LyapF_1(\tseffFt_1,\tseffFt_3)$ along the trajectories of Subsystem~\eqref{eq:GT_eff} satisfies Equation~\eqref{eq:increment_lyapF_1} for all $\x \in \cCi^N$ and some $\bconst > 0$ .
   Further, we rewrite Subsystem~\eqref{eq:aux_upd} as a perturbed version of a gradient tracking algorithm with an arbitrarily fixed $x \in \cCi^N$.
   Namely,
   \begin{subequations}\label{eq:cascade_of_GT}
      \begin{align}
         \begin{bmatrix}
            \tseffFtp_1 
            \\
            \tseffFtp_3
         \end{bmatrix} &\!=\! \fgt(\x, \tseffFt_1,\tseffFt_3)
         \label{eq:GT_eff_2}\\   
         \begin{bmatrix}
            \tseffFtp_2
            \\
            \tseffFtp_4 
         \end{bmatrix}
         &=
         \fgteff(\x, \tseffFt_2, \tseffFt_4) + \drifteff(\x,\tseffFt_1,\tseffFt_2),
         \label{eq:GT_aux_eff}
      \end{align}
   \end{subequations}
   where
      \begin{align*}
         &\fgteff\!(\x, \tseffFt_2, \tseffFt_4) 
         \notag\\
         &\hspace{40pt}\coloneq\! \begin{bmatrix}
            \adjKron \tseffFt_2 \!-\! \stepv \left(\Rmat\tseffFt_4 \!+\! \Gv(\x,\1\thh(\x), \tseffFt_2 \!+\! \1\vstar(\x))\right)  
            \\
            \Rmat\T \adjKron\Rmat \tseffFt_4 \!+\! M \Gv(\x,\1\thh(\x), \tseffFt_2 \!+\! \1\vstar(\x)) 
         \end{bmatrix}
         \notag\\
         &\hspace{13pt}\hspace{40pt} +
         \begin{bmatrix}
            \stepv I 
            \\
            - M
         \end{bmatrix}
         \Gv(\x,\1\thh(\x), \1\vstar(\x))
   \\
         &\drifteff(\x,\tseffFt_1,\tseffFt_2) \coloneq
         \begin{bmatrix}
         -\stepv I
         \\
         M 
      \end{bmatrix}\DGv(\x,\tseffFt_1,\tseffFt_2),
      \end{align*}
in which we define $\DGv(\x,\tseffFt_1,\tseffFt_2) \coloneq \Gv(\x,\tseffFt_1 + \1\thh(\x), \tseffFt_2 + \1\vstar(\x)) - \Gv(\x,\1\thh(\x), \tseffFt_2 + \1\vstar(\x))$. 
System~\eqref{eq:GT_aux_eff} with $\tseffFt_1=0$, is an istance of the gradient tracking algorithm applied to Problem~\eqref{eq:aux_problem} for any fixed $x \in \cCi^N$.
Indeed, $\tseffFt_1=0$ implies $\drifteff(\x,0,\tseffFt_2) = 0$.
Since $\Hess(\x,\thh(\x))$ is positive definite for all $\x \in \cCi^N$ (cf. Assumption~\ref{ass:lower_cost}) and the function $\Gv(\x,\1\thh(\x), \tseffFt_2 + \1\vstar(\x))$ is Lipschitz continuous in $\tseffFt_2$, we are entitled to apply~\cite[Theorem~4.3]{notarnicola2023gradient}.
It guarantees that there exist $P_2 \in \R^{(2N-1)\dimth \times (2N-1)\dimth}$ positive definite, $\bstepv > 0$, and a function $\LyapeffF_2 : \R^{(2N-1)\dimth} \to \R$ 
\begin{align*}
   \LyapeffF_2(\tseffFt_2,\tseffFt_4) \coloneq 
   \begin{bmatrix}
      \tseffFt_2
      \\
      \tseffFt_4
   \end{bmatrix}\T 
   P_2 
   \begin{bmatrix}
      \tseffFt_2
      \\
      \tseffFt_4
   \end{bmatrix},
\end{align*}
such that for all $\stepv \in (0,\bstepv)$,
it holds
\begin{align}
   \LyapeffF_2(\fgteff(\x, \tseffFt_2, \tseffFt_4)) - \LyapeffF_2(\tseffFt_2,\tseffFt_4) \leq - b'\norm{\begin{bmatrix}\tseffFt_2\\\tseffFt_4\end{bmatrix}}^2,
   \label{eq:increment_lyapF_eff}
\end{align}
for all $\tseffFt_2, \tseffFt_4 \in \R^{(2N-1)\dimth}$, $\x \in \cCi^N$, and some $b' > 0$. 
Then, let $\LyapeffF: \R^{(4N-2)\dimth} \to \R$
\begin{align*}
   \LyapeffF(\tseffFt) \coloneq \LyapF_1(\tseffFt_1,\tseffFt_3) + \preff \LyapeffF_2(\tseffFt_2,\tseffFt_4),
\end{align*}
be a candidate Lyapunov function for System~\eqref{eq:cascade_system_eff}, with $\preff > 0$ a parameter to be selected.
Since both $\LyapF_1$ and $\LyapeffF_2$ are quadratic and positive definite, the bounds~\eqref{eq:lyapunov_boundary_layer_eff_1} and~\eqref{eq:lyapunov_boundary_layer_eff_3} are trivially verified.
Let us now verify~\eqref{eq:lyapunov_boundary_layer_eff_2}.
We start by analyzing the increment $\Delta \LyapeffF_2(\tseffFt_1, \tseffFt_2, \tseffFt_4§) \coloneq \LyapeffF_2(\fgteff(\x, \tseffFt_2, \tseffFt_4) + \drifteff(\x,\tseffFt_1,\tseffFt_2)) - \LyapeffF_2(\tseffFt_2,\tseffFt_4)$ along the trajectories of System~\eqref{eq:GT_aux_eff}, thus obtaining
\begin{align*}
   \Delta \LyapeffF_2(\tseffFt_1, \tseffFt_2, \tseffFt_4) 
   &\!=
   \LyapeffF_2(\fgteff(\x, \tseffFt_2, \tseffFt_4)) \!-\! \LyapeffF_2(\tseffFt_2,\tseffFt_4) 
   \notag\\
   &\!\hspace{10pt} +\! 2 \fgteff(\x,\tseffFt_2,\tseffFt_4)\T P_2 \drifteff(\x,\tseffFt_1,\tseffFt_2)    
   \notag\\
   &\!\hspace{10pt} +\! \drifteff(\x,\tseffFt_1,\tseffFt_2)\T P_2 \drifteff(\x,\tseffFt_1,\tseffFt_2).
\end{align*}
Let $\Lip_{\drifteff} > 0$ and $\Lip_{F} > 0$ be the Lipschitz constants of $\drifteff(\x,\tseffFt_1,\tseffFt_2)$ and $\fgteff(\x, \tseffFt_2, \tseffFt_4)$, respectively.
Then, consider $\Lip \coloneq \Lip_{\drifteff} \Lip_{F}$.
We bound the increment $\Delta \LyapeffF_2(\tseffFt_1, \tseffFt_2, \tseffFt_4)$ as follows
\begin{align}
   \Delta \LyapeffF_2(\tseffFt_1, \tseffFt_2, \tseffFt_4) 
   &\stackrel{(a)}{\leq} - b' \norm{\begin{bmatrix}\tseffFt_2\\\tseffFt_4\end{bmatrix}}^2
   + 2 \Lip \norm{P_2} \norm{\begin{bmatrix}\tseffFt_2\\\tseffFt_4\end{bmatrix}} \norm{\tseffFt_1}
   \notag\\
   &\hspace{10pt}
   + \Lip_{\drifteff}^2 \norm{P_2} \norm{\tseffFt_1}^2
   \notag\\
   &\stackrel{(b)}{\leq} - b' \norm{\begin{bmatrix}\tseffFt_2\\\tseffFt_4\end{bmatrix}}^2 + 2 \Lip \norm{P_2} \norm{\begin{bmatrix}\tseffFt_2\\\tseffFt_4\end{bmatrix}} \norm{\begin{bmatrix} \tseffFt_1\\ \tseffFt_3\end{bmatrix}} 
   \notag\\
   &\hspace{10pt}
   + \Lip_{\drifteff}^2 \norm{P_2} \norm{\begin{bmatrix} \tseffFt_1\\ \tseffFt_3\end{bmatrix}}^2,
   \label{eq:bound_increment_lyapF_eff_2}
\end{align}
where in $(a)$ we use~\eqref{eq:increment_lyapF_eff} and the Cauchy-Schwarz inequality and the Lipschitz continuity of $\fgteff(\x,\tseffFt_2,\tseffFt_4)$ and $\drifteff(\x,\tseffFt_1,\tseffFt_2)$, while in $(b)$ we use the fact that $\norm{\tseffFt_1} \leq \norm{\col(\tseffFt_1,\tseffFt_3)}$.
We can combine~\eqref{eq:bound_increment_lyapF_eff_2} with Equation~\eqref{eq:increment_lyapF_1} to bound the increment of $\LyapeffF(\tseffFt)$ along the trajectories of System~\eqref{eq:cascade_of_GT} as follows
\begin{align*}
   \Delta \LyapeffF(\tseffFt)
   &\leq - \begin{bmatrix}
      \norm{\begin{bmatrix}\tseffFt_1\\\tseffFt_3\end{bmatrix}}
      \\[0.8em] 
      \norm{\begin{bmatrix}\tseffFt_2\\\tseffFt_4\end{bmatrix}}
   \end{bmatrix}\T
   \underbrace{\begin{bmatrix}
      b - \preff t'_1 & -\preff t'_2
      \\
      -\preff t'_2 & \preff b'
   \end{bmatrix}}_{Q_2(\preff)}
   \begin{bmatrix}
      \norm{\begin{bmatrix}\tseffFt_1\\\tseffFt_3\end{bmatrix}}
      \\[0.8em]
      \norm{\begin{bmatrix}\tseffFt_2\\\tseffFt_4\end{bmatrix}}
   \end{bmatrix}, 
\end{align*}
where $t'_1 \coloneq \Lip_{\drifteff}^2 \norm{P_2}$ and $t'_2 \coloneq \Lip \norm{P_2}$. 
By selecting $\preff \in (0,\bar{\alpha}')$ with $\bar{\alpha}' \coloneq \min\{\frac{b}{t'_1}, \frac{b'b}{b'(t'_1+{t'_2}^{2})}\}$ the Sylvester criterion ensures the positive definiteness of $Q_2(\preff)$. 
Thus, also~\eqref{eq:lyapunov_boundary_layer_eff_2} is achieved and the proof concludes.

\bibliographystyle{IEEEtran}
\bibliography{bibliography}

\end{document}